\documentclass{amsart}
\usepackage{graphicx} 
\usepackage{amsmath}
\usepackage{amssymb}
\usepackage{amsrefs}
\usepackage{amsthm}
\usepackage{graphicx}
\usepackage{subcaption}
\usepackage{parskip}
\usepackage{xcolor}
\usepackage{color}
\usepackage{enumitem}
\usepackage{fullpage}
\usepackage[pagewise]{lineno}
\usepackage{pinlabel}

\usepackage[margin=1.5in]{geometry}

     \theoremstyle{definition}
      \newtheorem{theorem}{Theorem}[section]
      \newtheorem*{theorem*}{Theorem}
      \newtheorem*{pairing fact}{Pairing Fact}
      \newtheorem{definition}[theorem]{Definition}
            \newtheorem{remark}[theorem]{Remark}
      
      \newtheorem{example}[theorem]{Example}
            \newtheorem{question}[theorem]{Question}
      \newtheorem{conjecture}[theorem]{Conjecture}
      \newtheorem{proposition}[theorem]{Proposition}
      \newtheorem{corollary}[theorem]{Corollary}
      
      \newtheorem{lemma}[theorem]{Lemma}

\newcommand{\co}{\mskip0.5mu\colon\thinspace} 

\newcommand{\R}{\mathbb{R}}

\newcommand{\boundary}{\partial}
\newcommand{\mc}[1]{\mathcal{#1}}
\newcommand{\nil}{\varnothing}
\newcommand{\defn}[1]{\textbf{#1}}
\newcommand{\wihat}[1]{\widehat{#1}}

\title{Raccoon diagrams for knots and links}
\author{Henry Riley, Scott Taylor}

\begin{document}

\begin{abstract}
    We introduce a family of nonalternating knot and link diagrams, called ``raccoon diagrams''. In these diagrams, the nonalternating faces are partitioned into ``patches'' and ``rings''. We use Menasco's techniques to show that knots and links with raccoon diagrams admit no essential and meridionally incompressible closed, orientable surfaces in their complements. We also show that as long as there is at least one ring, then it admits an essential tangle decomposition and is hyperbolic. If there are no rings and there are $m \geq 1$ patches, then the diagram is $m$-almost alternating. We frame our work so that our methods are easily adapted to spatial graphs, diagrams on surfaces other than a sphere, and certain types of handle decompositions of knot/link exteriors.
\end{abstract}

\maketitle

\section{Introduction}

Alternating knots and links in $S^3$ are among the most important classes of knots and links, primarily because many of their topological properties can be deduced from an alternating diagram on a Heegaard sphere in $S^3$. Menasco \cite{Menasco1} began the modern study of alternating knots through the introduction of ``Menasco bubbles''. He used this structure to show:

\begin{theorem*}[{Menasco \cite{Menasco1}}]
If $L \subset S^3$ is a link with a prime alternating diagram $D$ on a Heegaard sphere, then: $L$ is not a split link, is not composite and the exterior of $L$ admits no c-essential\footnote{We use the term \defn{essential} to mean incompressible, not boundary-parallel, and not a 2-sphere bounding a 3-ball. The term \defn{c-essential} means essential and meridionally incompressible. Incompressible means that there is no essential simple closed curve on the surface bounding a disc in the complement of the surface. Meridionally incompressible (or ``cut-incompressible'' or ``pairwise incompressible'') means that any simple closed curve in the surface that bounds a disc (called a \defn{cut disc}) in the complement of the surface intersecting the knot or link in a single point also bounds such a disc in the surface. The word ``c-inessential'' abbreviates the ``c'' of ``compressing disc'' and the ``c'' of ``cut disc''. It was introduced by Tomova in \cite{Tomova}.}, closed, orientable surface. In particular, $L$ does not admit an essential sphere or torus in its exterior.
\end{theorem*}

Menasco and Thistlethwaite \cites{MT-geometricnontrivalt, MT-AltSurfaceswithBdry} extended Menasco's work so as to apply to surfaces with boundary. From their work, it follows that a knot or link $L$ with a reduced, connected, alternating diagram is also not the unknot, and if it is a torus knot or link, then the diagram $D$ is the standard diagram of the $(2,p)$ torus knot or link. 

Alternating diagrams of knots and links are also important due to their close relationship to the Kauffman bracket. Kauffman \cite{Kauffman}, Murasugi \cite{Murasugi}, and Thistlethwaite \cite{Thistlethwaite-spanning} used the bracket polynomial (i.e. a renormalized Jones polnomial) to show that reduced alternating diagrams minimize crossing number among all diagrams for the knot or link they represent. This work raises the natural question:

\begin{question}
    To what extent do knots and links with nonalternating diagrams whose nonalternating structure is highly controlled share the properties of alternating knots and links? 
\end{question}

Among the many families of diagrams sharing important properties with nonalternating diagrams are the ``almost alternating diagrams'' of \cite{Adams-almostalt} and Thistlethwaite's ``adequate diagrams'' \cite{Thistlethwaite}. A diagram is \defn{almost alternating} if changing a single crossing converts it into an alternating diagram. The authors of \cite{Adams-almostalt} prove Menasco's theorem for knots and links with almost alternating diagrams, using Menasco bubbles. More generally, a diagram is \defn{$m$-almost alternating} if changing $m$ crossings converts it into an alternating diagram. Those crossings are termed \defn{dealternators}. 

The definitions (see Section \ref{sec: adequate}) of ``adequate diagram'', and the related ``semi-adequate'',  were designed precisely so that the proof that reduced alternating diagrams minimize crossing number applies: reduced adequate diagrams minimize crossing number. Alternating diagrams are adequate, as are diagrams that are a nonalternating connected sum of alternating knots. Thistlethwaite \cite{Thistlethwaite} shows that the closure of certain rational tangles summed in a star-formation are adequate. On the other hand, almost alternating diagrams are never adequate; however in \cite{Adams-almostalt}, the authors show that the breadth of the Kauffman bracket can be used to give a lower bound on crossing number. They also suggest (see \cite[Open Problem (6)]{Adams-almostalt}) that if a diagram has dealternators spread far apart in an alternating grid, then the diagram should minimize crossing number. Ozawa \cite{Ozawa} asks what properties of a knot or link with a (semi-)adequate diagram can be detected from the diagram. Futer, Kalfagianni, and Purcell \cite[Problem 10.6]{FKP} promote aspects of this to the conjecture that a (semi-)adequate knot is prime if and only if every one of its reduced (semi-)adequate diagrams is prime. Our work shows this to be the case for a certain class of adequate diagrams.

\begin{figure}[ht]
\includegraphics[scale=0.5]{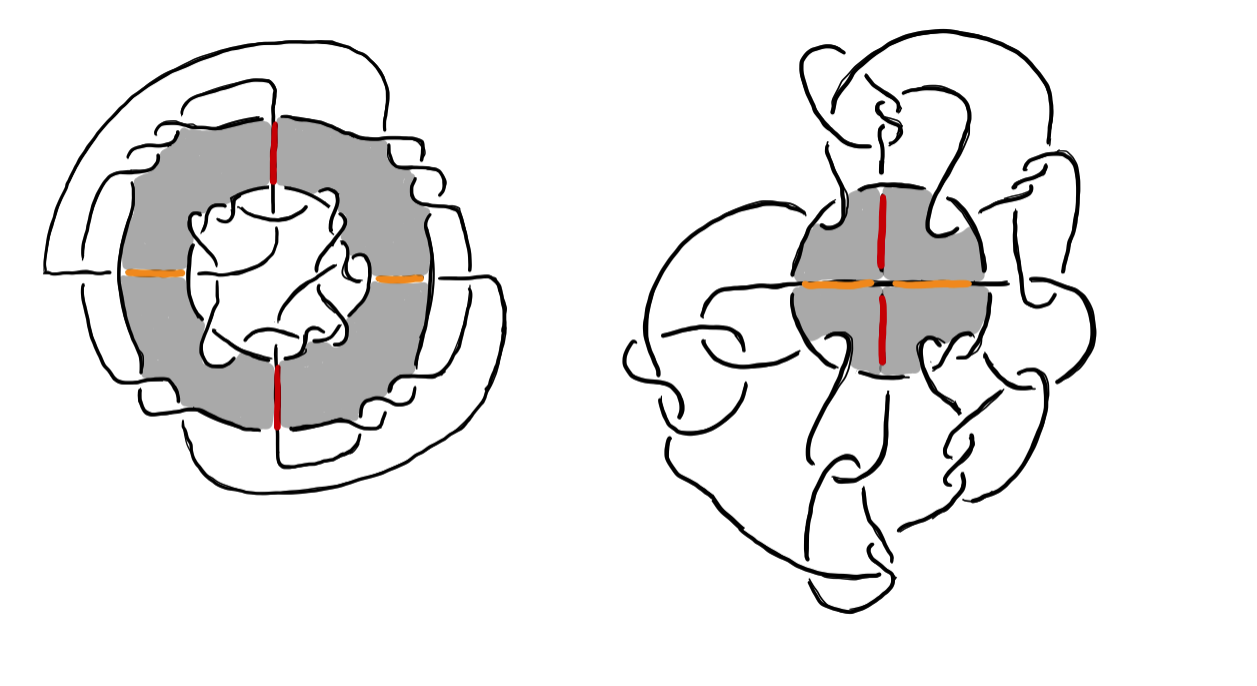}
\caption{Two examples of raccoon knot diagrams. The left diagram has a single ring (highlighted in gray). The right diagram has a single patch (highlighted in gray). It is almost alternating, with dealternator at the center of the patch. The nonalternating edges in each are highlighted: underedges in red and overedges in orange. In general, a raccoon diagram can have arbitrarily many rings and patches.}
\label{ringpatch}
\end{figure}

In this paper, we introduce a family of nonalternating diagrams we call \defn{raccoon diagrams}. Two examples are shown in Figure \ref{ringpatch}. Informally, these diagrams have large alternating regions separated by non-alternating rings and containing non-alternating patches. The rings correspond to ``non-alternating tangle sums'' (involving tangles with more than two strands). If a raccoon diagram has no patches, then it is adequate. On the other hand, if a raccoon diagram has no rings and $m$-patches, then the diagram is $m$-almost alternating, and the crossings at the center of each patch are a set of dealternators. In Example \ref{ex: almost alt} we comment further on the relationship between raccoon diagrams and $m$-almost alternating diagrams. In Remark \ref{patch adequacy} we comment on the relationship to adequate diagrams.

We prove:

\begin{theorem}\label{main thm}
    Suppose that a knot or link $L \subset S^3$ has a prime raccoon diagram. Then $L$ admits no c-essential orientable closed surface in its exterior. Additionally, the rings give rise to an essential tangle decomposition for $L$; consequently, if there is at least one ring, then $L$ is hyperbolic.
\end{theorem}

For clarity, Theorem \ref{main thm} is proved in two steps. Proposition \ref{thm: closed and prime} shows that $L$ is not split, not composite, and contains no c-essential, closed orientable surface. Proposition \ref{Ess tangle} addresses the claim about tangle decompositions. In Section \ref{sec: adequate}, we show that when there are no patches $L$ is adequate.

We conjecture:

\begin{conjecture}
    If a knot or link $L$ has a raccoon diagram, then $L$ is hyperbolic.
\end{conjecture}

Proposition \ref{main thm} shows that the conjecture holds if there is at least one ring. Perhaps nontriviality in the case when there are only patches can be shown using either the Kauffman bracket (see Section \ref{sec: adequate}), Menasco-Thistlethwaite's methods \cite{MT-geometricnontrivalt}, or Kindred's methods \cite{Kindred}. If every knot with a raccoon diagram is nontrivial, then the crossing changes of an alternating diagram converting it to an unknot diagram must have at least two that are close together.

\subsection{Connections, Context, and Additional Motivation}


Menasco bubbles have proven to be useful in a number of settings. Most closely connected to our work, we note that Menasco \cite{Menasco2} also gives criteria for determining if surfaces in Menasco standard form are essential. This is developed in \cite{HTT1}. The paper \cite{HTT2} extends Menasco's techniques to the study of Conway spheres in alternating link exteriors. It is likely that it is similarly possible to classify Conway spheres in relation to raccoon diagrams. 

Alternating diagrams have also been studied in the context of diagrams on surfaces other than Heegaard spheres. For example, `toroidally alternating knots'' \cite{Adams-toroidally} are knots with alternating diagrams on a Heegaard torus. Adams \cite{Adams-toroidally} proved Menasco-like theorems for toroidally alternating knots. Almost alternating knots are also toroidally alternating. Tsukamoto \cites{Tsukamoto1, Tsukamoto2} gave definitive answers to the question of when an almost alternating diagram is the diagram of the split link or unknot. Adams \cite{Adams-toroidally} proved Menasco-like theorems for toroidally alternating knots. Some knots and links have alternating diagrams on higher genus surfaces that are amenable to study using Menasco's techniques \cites{Lin}.  Howie--Purcell \cite{HP} and Purcell--Su \cite{PS} give very strong extensions of Menasco's theorems to this context, as well as a helpful survey of previous work. Although we focus on diagrams on a Heegaard sphere, our analysis of Menasco circles should be easy to adapt to diagrams on other surfaces.   

A number of authors have also extended aspects of Menasco's work to spatial graphs, using various definitions. Flapan and Howards \cite{FH} survey previous efforts to define and study alternating diagrams of spatial graphs. Both Howie--Purcell \cite[Definition 2.6]{HP} (in the context of alternating diagrams on higher genus surfaces) and Flapan--Howards (in the context of spatial graphs) shift attention to the faces of an alternating diagram. We find that perspective helpful and rely on it. Consequently, it is likely that our work can be easily adapted to the context of spatial graphs. 

Menasco bubbles are a type of handle decomposition of a knot exterior. As motivation for some of our setup, we briefly describe how this works. Let $P \subset S^3$ be a Heegaard sphere containing a reduced, connected knot or link diagram. $P$ divides $S^3$ into two 3-balls, one of which is above $P$ and one below $P$. At each crossing $x$ of the diagram, consider a 3-ball $B_x$ (called a \defn{crossing ball}) centered at $x$, divided by $P$ into two half-balls $B_\pm$. Consider the knot or link $L$ as coinciding with the diagram outside of these 3-balls and then having two strands in $\boundary B_x$, one running over the the top of $\boundary B_x$ and the other running over the bottom of $\boundary B_x$. The projection of these two strands through $B_x$ onto $P$ produces a neighborhood of $x$ in the diagram. By considering the tops (resp. bottoms) of each such $\boundary B_x$ together with $P\setminus \bigcup\limits_x B_x$ we obtain a sphere $S_+$ (resp. $S_-$). From these spheres, we build a handle structure on the exterior of $L$ as follows.

The handle structure has two 0-handles $B_+, B_-$. The 0-handle $B_+$ is obtained by slightly shrinking the ball that is above $S_+$, and $B_-$ is obtained by slightly shrinking the ball that is below $S_-$. For each face $F$ of the diagram, we have a 1-handle $F' \times [-1,1]$ where $F'$ is obtained by slightly shrinking $F$. The 1-handle has one end on $\boundary B_+$ and the other on $\boundary B_-$. Each crossing $x$ produces a 2-handle $H_x$. The 2-handle can be thought of as a thickened octagon where the edges of the octagon alternate between arcs on $\boundary B_-$, arcs in the boundaries of the 1-handles corresponding to the faces incident to $x$, and arcs in $\boundary B_\pm$. The arcs in $\boundary B_+$ (resp. $\boundary B_-$) lie on opposite sides of the overstrand (resp. understrand) of $L$ at $x$. Menasco's ``standard form'' corresponds to putting a surface into normal form with respect to this handle structure. This can be done for any incompressible and meridionally-incompressible surface, regardless of whether or not the diagram is alternating. Menasco's analysis of curves on $S_\pm$ then corresponds to an analysis of the intersection of the normal surface with $\boundary B_\pm$. When the diagram is alternating, this analysis becomes especially tractable.  A number of authors (for instance, \cites{Lackenby, FKP, HP, PS} among many others) have developed and extended the interpretation of Menasco's bubbles as a handle structure; it is especially useful for understanding hyperbolic structures. 

One curious feature of Menasco's work in \cite{Menasco1} is that it is sometimes necessary to switch between considering the intersection of the surface in standard form with $S_-$ and $S_+$ (see, for example, \cite[Lemma 2]{Menasco1}). In this paper, we avoid switching between $S_-$ and $S_+$ as much as possible. One reason for this is to ensure that our analysis of the curve combinatorics will apply to handle decompositions similar to Menasco's but with more than two 0-handles. Such handle decompositions and analysis play a role in some of the generalizations of Menasco's work (eg. \cite{FKP}). In what follows, we clearly separate out when we make use of $B_-$ and $B_+$. This may help in showing that if a knot or link exterior has a certain type of handle decomposition, where the structure induced by the 1-handles and 2-handles on the boundary of some 0-handle is analogous to that arising from the Menasco bubbles for an alternating knot or our raccoon diagrams, then a c-essential surface in the knot/link exterior can be isotoped to a normal form disjoint from the 0-handle.

\subsection{Outline}

Section \ref{raccoon diagrams1} defines raccoon diagrams.

Section \ref{sec:Diagrams} introduces our formalism of diagrams and proves some elementary facts about raccoon diagrams.

Section \ref{sec: Menasco Circles} defines ``Menasco circles'' in preparation for applying Menasco's perspective to raccoon diagrams.

Section \ref{raccoon diagrams2} goes further and provides a detailed analysis of Menasco circles in raccoon diagrams, showing that if the ``Pairing Fact'' is satisfied, then any collection of Menasco circles with at most two punctures must be empty.

Section \ref{sec: closed surf} applies the analysis of Menasco circles to rule out the existence of c-essential, closed, orientable surfaces and meridional annuli in the exteriors of knots and links with raccoon diagrams.

Section \ref{sec: surf bd} explains how to use the previous work to show that rings in a raccoon diagram give rise to essential tangle decompositions.

Finally, Section \ref{sec: adequate} shows that raccoon diagrams without patches are adequate. 

\subsection{Acknowledgements and AI statement}
We thank Jon Mears for helpful conversations in the very early stages of this work and Thomas Kindred for encouragement and feedback on our first draft. His comments contributed significantly to the introductory framing of our work. No LLM/generative AI was used for any aspect of this work.

\section{Raccoon Diagrams}\label{raccoon diagrams1}
A diagram $D = (P,G)$ consists of a 4-valent graph $G$ embedded in a closed surface $P$, equipped with over/under information at each vertex. In this section, we assume familiarity with diagrams, deferring some formal definitions until Section \ref{sec:Diagrams}.

The diagram $D = (P,G)$ is \defn{prime} if it contains at least one crossing and any simple closed curve in $P$ transverse to $G$ that intersects $G$ in two or fewer points bounds a disc in $P$ which is either disjoint from $G$ or intersects $G$ in a single arc. When $P$ is a sphere, a non-prime diagram is best studied by decomposing it into prime pieces.

\begin{definition}\label{edge def}
An \defn{underedge} (resp. \defn{overedge}) of a diagram is an edge both of whose endpoints are understrands at their endpoints. An edge is \defn{nonalternating} if it is an overedge or underedge and \defn{alternating} otherwise. A face $F$ of a diagram is \defn{alternating} if it has the property that every edge in its boundary $\boundary F$ (i.e. the boundary of the path-metric closure of the interior of the face) is an alternating edge. A face is \defn{nonalternating} otherwise. Lemma \ref{num nonalt} shows that the boundary of a face must contain the same number of overedges and underedges.
\end{definition}

\begin{definition}\label{sq nonalt}
Suppose that $D$ is a diagram for $L$ and that $F$ is a disc face. We say that $F$ is \defn{squarely nonalternating} if $\boundary F$ contains exactly two nonalternating edges. We think of a squarely nonalternating face as a square: two opposite sides are nonalternating (one an overedge and one an underedge) and each of the other sides is the union of (zero or more) alternating edges in $G$. We allow the possibility that the overedge and underedge share one or both endpoints. 
\end{definition}

\begin{remark}
    If $F$ is a squarely nonalternating face such that the nonalternating edges share both endpoints, then a Reidemeister II move will decrease the number of crossings of the diagram. Our additional hypotheses will end up ruling out this situation.
\end{remark}

\begin{definition}
The diagram $D$ is \defn{squarely nonalternating} if it is nonalternating, every face is a disc, and every nonalternating face is squarely nonalternating.
\end{definition}

\begin{example}
    Suppose that $D$ is a prime almost alternating diagram for a link $L \subset S^3$ on a Heegaard sphere $P$. Suppose $x$ is a dealternator. The primality of $D$ implies that the four faces adjacent to $x$ are distinct. Since changing the crossing at $x$ produces an alternating diagram, all other faces are alternating. Hence, the four faces containing $x$ are each squarely nonalternating. In each, the overstrand and understrand share an endpoint. If there is a second dealternator, the two dealternators must, therefore, share all of the incident faces. It follows, as in \cite[Proposition 2.4]{Tsukamoto1}, that the diagram is a two-crossing diagram of the split link of two components.
\end{example}

Suppose that $D$ is squarely nonalternating, and that $F_1$ is a nonalternating face. The face $F_2$ adjacent to $F_1$ along the overedge of $\boundary F_1$ is also nonalternating and therefore squarely nonalternating. Let $F_3$ be the face adjacent to $F_2$ along its underedge. The face $F_3$ is also nonalternating and, therefore, squarely nonalternating. Hence, it is adjacent to another nonalternating face along its overedge. Continuing in this way we get a sequence $F_1, F_2, \hdots $ of squarely nonalternating faces such that adjacent faces in the sequence are adjacent along nonalternating edges. Thus, there is a sequence $ F_1, F_2, \hdots$ of faces where $F_{i}$ and $F_{i+1}$ are adjacent along a nonalternating edge. The sequence must be finite. We call the union $R$ of these faces a \defn{squarely nonalternating cycle}.  

Suppose that $R$ is a squarely nonalternating cycle. The union of the alternating edges of $G$ in the boundaries of the faces of $R$ is denoted $\boundary R$. Observe that $\boundary R$ has zero, one, or two components. If it has zero components, then no face of $R$ has any alternating edges in its boundary, so the diagram is a two-crossing diagram of a 2-component unlink. A squarely nonalternating cycle with a single boundary component is a disc or M\"obius band. Otherwise, it is an annulus. If it is a disc, we call it a (squarely nonalternating) \defn{patch}. If it is an annulus or a M\"obius band, we call it a (squarely nonalternating) \defn{ring}.

\begin{figure}
    \includegraphics[scale=0.4]{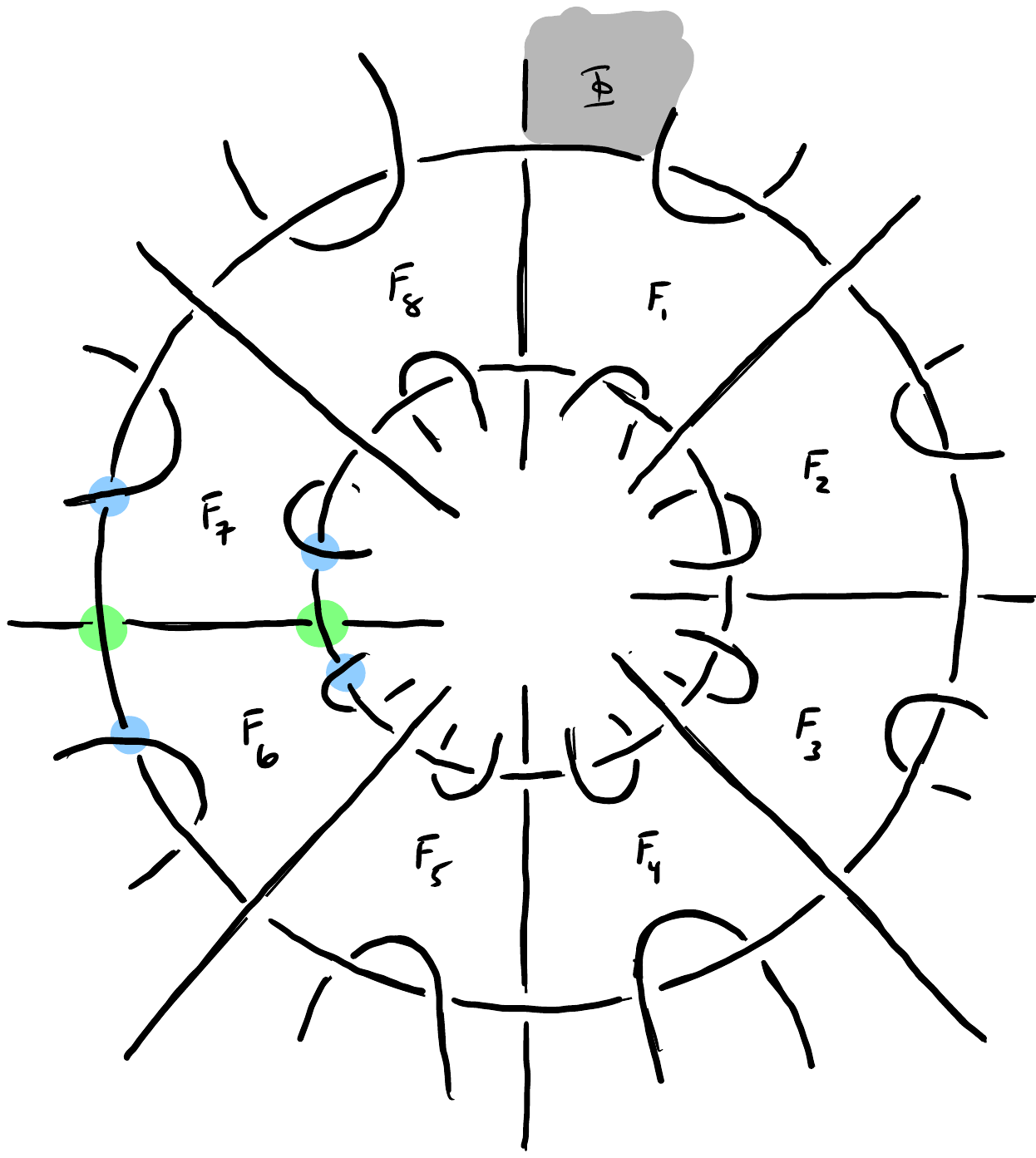}
    \caption{An example of a squarely nonalternating ring $F_1, F_2,  \hdots, F_8$ lying as a portion of some diagram. This example was drawn highly symmetric for convenience; in general there need not be symmetry. A face $\Phi$ adjacent to the squarely nonalternating ring is indicated. Two examples of critical vertices and four examples of bar vertices are indicated in green and blue, respectively.} 
    \label{fig:SqNonAlt}
\end{figure}

\begin{definition}
If $\Phi$ is a face of $G$ not contained in a particular squarely nonalternating cycle $R$ but which is adjacent to a face in $R$, we say that $\Phi$ \defn{neighbors} $R$.

Suppose that $F$ is a squarely nonalternating face. A vertex $x \in \boundary F$ of $G$ is a \defn{critical vertex} if it is the endpoint of an underedge. If $x$ is not also the endpoint of an overedge, then each edge of $G$ which is an overstrand at $x$ is a \defn{bar}. The endpoint of a bar that is not a critical vertex is a \defn{bar vertex}. Note that the end of the bar at a critical vertex is an overstrand at the critical vertex, and the end of the bar at a bar vertex is an understrand at the bar vertex. Figure \ref{fig:SqNonAlt} shows an example. 

A vertex $x$ which is incident to only nonalternating faces is a \defn{patch center}.
\end{definition}

We identify the following properties which specify some additional features of the squarely nonalternating cycles in a squarely nonalternating diagram. After their statement, we give examples of diagrams satisfying and not satisfying each property.

\begin{definition}
Suppose that $D = (P,G)$ is a prime squarely nonalternating diagram satisfying:
    \begin{enumerate}
        \item[(R1)] Each alternating edge lies in the boundary of at most one nonalternating face.        
        \item[(R2)]  An alternating face $\Phi$ neighbors at most one squarely nonalternating cycle $R$, and if it neighbors $R$, it does so along exactly one edge of $\boundary \Phi$. 
        \item[(R3)]  If $\Phi_1, \Phi_2$ are adjacent alternating faces such that $\boundary \Phi_1$ and $\boundary \Phi_2$ contain endpoints $x, y$ (respectively) of nonalternating edges of $G$, then $x = y$. 
        \item[(R4)] Suppose that $\Phi_1, \Phi_2$ are adjacent alternating faces containing distinct bar vertices $x',x''$ respectively in their boundaries. Then, $\Phi_1$ and $\Phi_2$ are adjacent along an edge with an endpoint at a critical vertex (necessarily containing the bars for $x', x''$).
    \end{enumerate}
A \defn{raccoon diagram} is a prime squarely nonalternating diagram, other than a two-crossing diagram of the two-component split link, satisfying (R1) - (R4).
\end{definition}

\begin{figure}
    \includegraphics[scale=0.5]{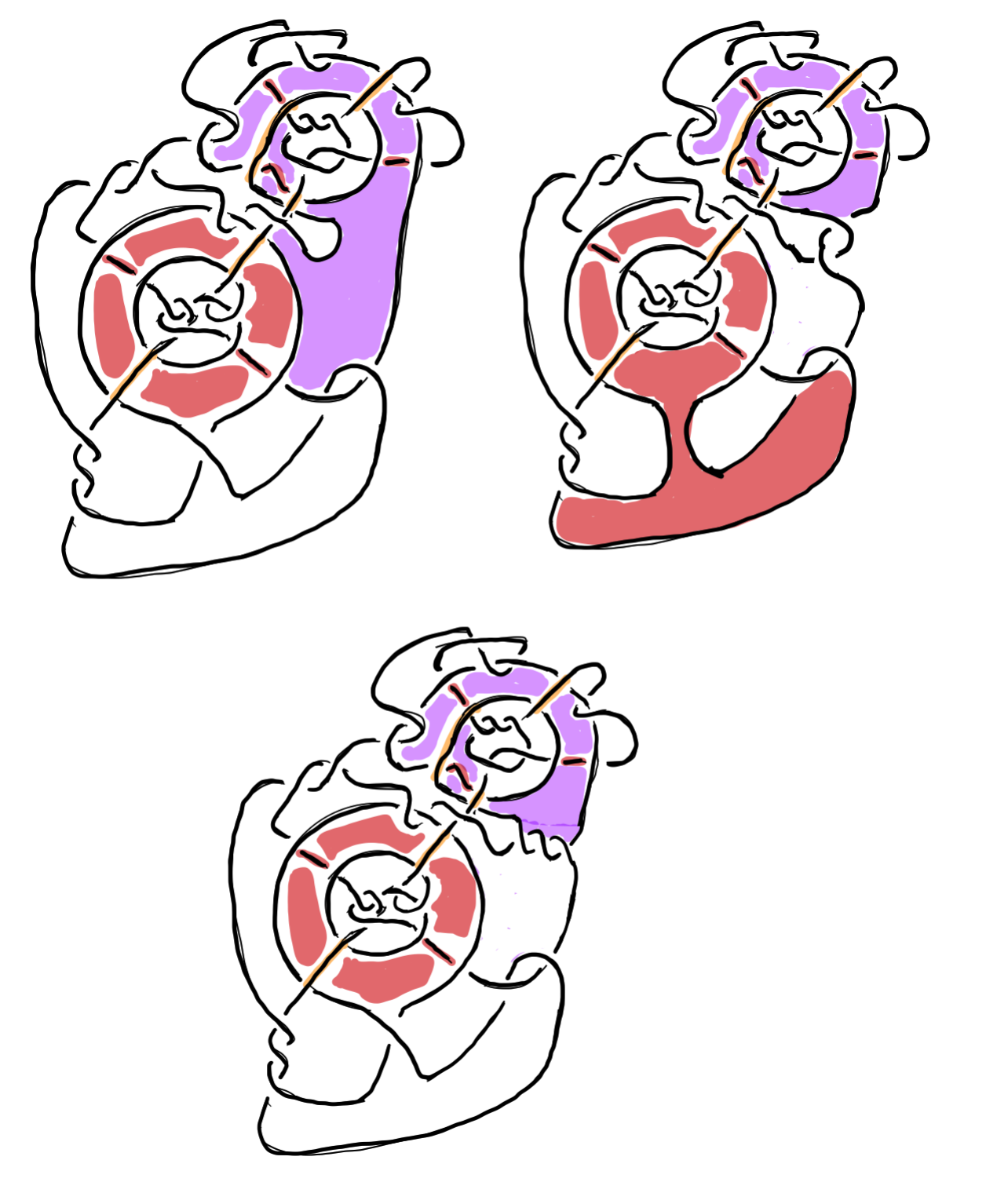}
    \caption{Examples of squarely nonalternating diagrams.}
    \label{fig:Props1}
\end{figure}

\begin{example}
    Figure \ref{fig:Props1} shows three examples of a squarely nonalternating diagram with two rings; one is shaded red, and one is shaded purple. The underedges are highlighted in red, and the overedges in orange. The example on the top left does not satisfy (R1) since there is an alternating edge in the boundary of two nonalternating faces. (It also does not satisfy (R2).) The example on the top right satisfies (R1) but not (R2). The bottom center example satisfies (R1) - (R4).
\end{example}

The hypotheses guarantee that squarely nonalternating rings are sufficiently separated from each other in the diagram and that along any squarely nonalternating ring, the alternating faces adjacent to the ring have very limited adjacencies. 

\begin{figure}
    \includegraphics[scale=0.65]{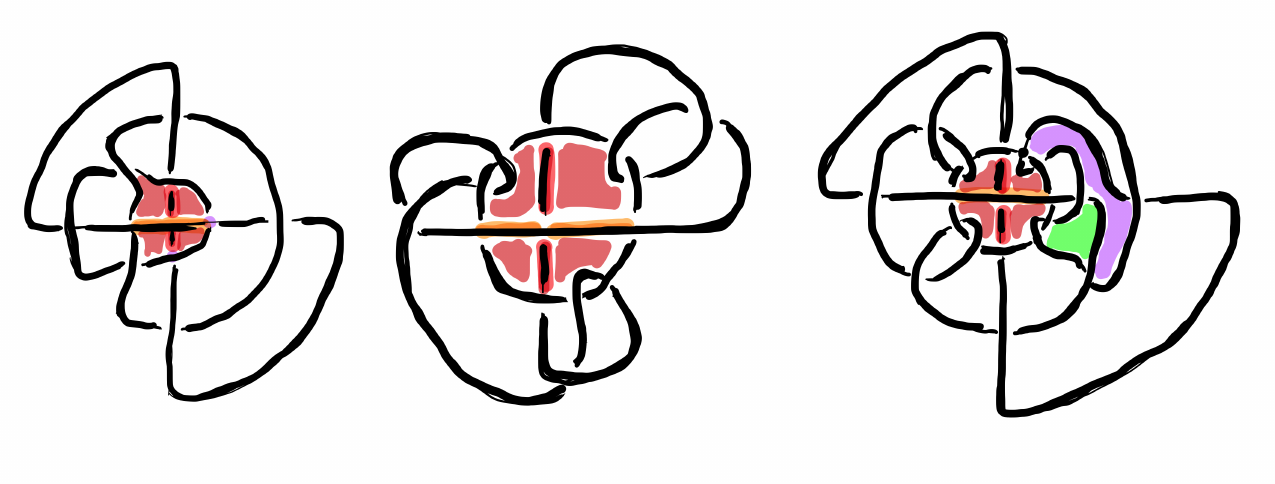}
    \caption{Examples of squarely nonalternating diagrams.}
    \label{fig:Props2}
\end{figure}

\begin{example}
    Figure \ref{fig:Props2} shows three examples of a squarely nonalternating diagram with a single ring; it is a patch, shaded in red. The underedges are highlighted in red, and the overedges in orange. All three satisfy (R1). The top left satisfies (R2) and (R4), but not (R3). The top right does not satisfy (R2). The bottom center satisfies (R2) and (R3), but not (R4).
\end{example}

\begin{example}\label{ex: almost alt}
    Suppose that $(P,G)$ is a raccoon diagram on a Heegaard sphere having no rings. If there are $m$-patches, then $(P,G)$ is $m$-almost alternating in the sense of \cite{Adams-almostalt}. We can relate some of the interesting examples in that paper to our setup.

    Any alternating projection can be made almost alternating by performing a Reidemeister II move. The resulting diagram is a squarely nonalternating diagram that fails (R2): there is an alternating face adjacent to two nonalternating faces. 

    The knot $8_{19}$ is the (4,5) torus knot. It is almost alternating. Figure 5.52 of \cite{Adams-KnotBook} shows an almost alternating projection. That projection is squarely nonalternating and has a single patch. However, it fails (R2) -- there is an alternating face incident to the patch along two edges. 

    The knot $10_{124}$ is the (3,5) torus knot and (5,3,-2) pretzel knot. It is almost alternating. Both its diagram in the Rolfsen knot table and its pretzel knot diagram (neither of which is an almost alternating projection) are squarely nonalternating with a single ring. However, both fail (R2) -- there are alternating faces which are adjacent to the ring along multiple edges.

    Finally, there is a 2-almost alternating projection of the Whitehead double of the trefoil (which is, of course, toroidal). That projection is squarely nonalternating with two patches. However, (R1) fails. There are two nonalternating faces adjacent along an alternating edge. 
\end{example}

\section{Diagram Formalities}\label{sec:Diagrams}

In this section, we formalize the definition of ``diagram'' and related notions. We prove some elementary facts that will be useful.  As discussed in the introduction, our formalization should make the adaptation to other settings particularly easy.

\begin{figure}[ht]
    \includegraphics[scale=0.5]{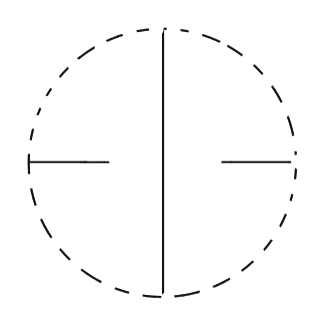}
    \caption{The Platonic Crossing Disc $(D, \gamma)$}
    \label{fig: crossing discs}
\end{figure}

The (platonic) \defn{crossing disc} is, as in Figure \ref{fig: crossing discs}, the pair $(D, \gamma)$ with
\[\begin{array}{rcl}
D &=& \{(x,y) \in \R^2 : x^2 + y^2 < 1\}, \text{ and }\\
\gamma &=& \{(0, y) : |y| < 1\} \cup \{(x, 0) : 1/2 \leq |x| < 1 \}
\end{array}
\]

The origin $(0,0)$ is the \defn{center} of the crossing. The arc $\{(0, y) : |y| \leq 1\}$ is the \defn{overstrand} of the crossing. The other two components of $\gamma$ that are not overstrands are \defn{understrands}.

\begin{definition}
A \defn{diagram} $(P,G)$ consists of a closed surface $P$, a graph $G$, and certain maps $\phi_x$ satisfying the following requirements.

The graph $G$ is embedded in $P$. Each vertex (or \defn{crossing}) of $G$ has degree 4. For each crossing $x$ choose a small open regular neighborhood $D_x \subset P$ of $x$ and a homeomorphism $\phi_x \co D \to D_x$, where $(D, \gamma)$ is the platonic crossing disc. We require that $\phi_x(0,0) = x$. Furthermore, letting $A = \{(x,y) \in D : x^2 + y^2 > 1/8\}$, we require that $\phi_x(\gamma \cap A) = G \cap \phi_x(A)$.

The image under $\phi_x$ of an overstrand (understrand) is an overstrand (understrand) at $x$ (respectively). Let $\mc{D} = \bigcup_x D_x$ and let $\phi(\mc{D}) = \bigcup_x \phi_x(D)$, where the unions are over all crossing vertices. 
\end{definition}

\begin{figure}[ht]
    \includegraphics[scale=0.4]{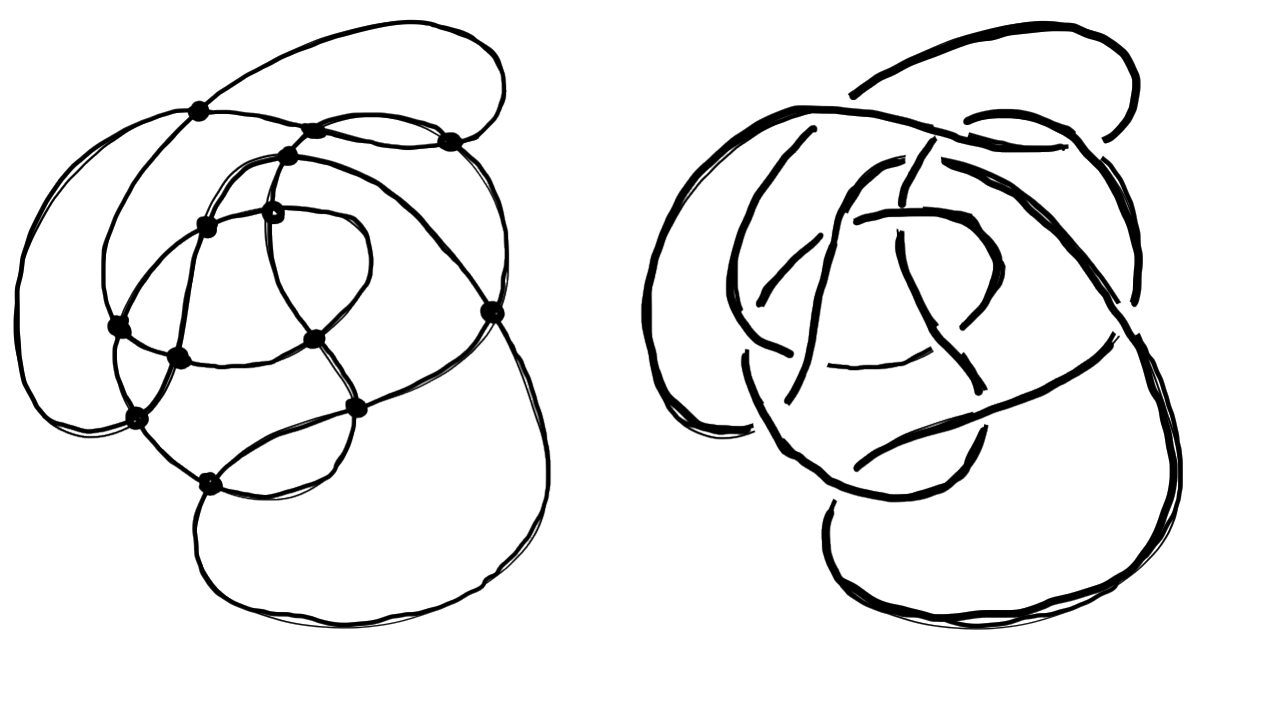}
    \caption{On the left is the 4-valent graph $G$ and on the right is $\left(G \setminus \mc{D} \right) \cup \phi(\mc{D})$ (for some choice of charts $\phi_x$)}
    \label{diagram}
\end{figure}

Instead of drawing the graph $G$, we will usually draw $\left(G \setminus \mc{D} \right) \cup \phi(\mc{D})$, as in Figure \ref{diagram}.

\begin{definition}
 An \defn{edge} $e$ of a diagram is an edge of the graph $G$. Removing the images of the drossing disc from the ends of $e$ produces the corresponding \defn{shrunken edge} $\widehat{e} = e \setminus \mc{D}$. If $x$ is an endpoint of $e$, we also refer to it as an endpoint of $\widehat{e}$. Likewise, if an end of $e$ is an overstrand (understrand) at $x$, so is that end of $\wihat{e}$. Indeed, we will freely apply terminology (eg. that in Definition \ref{edge def}) for $e$ to $\widehat{e}$. 
   \end{definition}

A diagram $D = (P, G)$ is \defn{reduced} if every crossing touches four distinct faces. If a diagram is not reduced, then there is a vertex $x$ which is incident to some face $F$ in two locations on $\boundary F$. There is, therefore, a simple closed curve $s$ in $P$ that is disjoint from $G$ except at $x$. We can perturb $s$ slightly so that it is transverse to $G$ and intersects $G$ in one or two points. If $D$ is prime, $s$ must bound a disc intersecting $G$ in a single arc, and we see that $D$ has a single crossing. Hence, $s$ intersects $G$ twice. At the crossing, we could have perturbed $s$ in one of two directions. In either case, the resulting curve bounds a disc intersecting $G$ in a single arc. It follows that $P = S^2$. Hence, apart from the case when $P = S^2$ and $G$ has a single vertex, a prime diagram is also reduced.  

In the remainder of this section, we collect a few basic results. In our definition of ``squarely nonalternating'' (Definition \ref{sq nonalt}), we need the following well-known result:

\begin{lemma}\label{num nonalt}
Suppose that $F$ is a face of a reduced diagram. Then for each component $\sigma$ of $\boundary F$ we have the number of overedges is equal to the number of underedges. If the diagram is not reduced, the same equation holds but the quantities should be counted according to the number of times circumnavigating $\sigma$ traverses each edge.
\end{lemma}
\begin{proof}
Let $\sigma$ be a component of $\boundary F$ and let $e$ be an edge of $\sigma$, having an end at a vertex $x$. Label the end of $e$ near $x$ as $+1$ if it is an overedge at $x$ and $-1$ if it is an underedge at $x$. As we traverse the loop $\sigma$, the labels sum to 0 since at each crossing there is an end of an edge labelled +1 and one labelled $-1$.  On the other hand, each overedge contributes +2 to the sum and each underedge contributes $-2$.
\end{proof}

\begin{lemma}
    Suppose that $D$ is a prime squarely nonalternating diagram satisfying (R1) and (R2) with a nonalternating face $F_0$ such that the underedge and the overedge of $F$ share both endpoints. Then $D$ is a two-crossing diagram of the split link of two components.
\end{lemma}
\begin{proof}
    Suppose $F_0$ is such a face; its overedge and underedge are the only edges in $\boundary F_0$. Let $F_{-1}$ and $F_{+1}$ be the nonalternating faces incident to the underedge and overedge (respectively) of $F_0$. Let $x, y$ be the two vertices contained in $\boundary F_0$. They also lie in $\boundary F_{-1}$ and in $\boundary F_{+1}$. Let $\Phi_x$ and $\Phi_y$ be the other faces incident to $x, y$ respectively. 

    There are four edges of $G$ incident to $x$ (resp. $y$). Two of them are the nonalternating edges of $F_0$. If one of the others is alternating, then by (R1), $\Phi_x$ (resp. $\Phi_y$) must be an alternating face. But this implies that $\Phi_x$ (resp. $\Phi_y$) is incident to the nonalternating cycle containing $F_{-1} \cup F_0 \cup F_{+1}$ along two distinct edges, contradicting (R2). 

    Thus, all four edges incident to $x$ and all four edges incident to $y$ are nonalternating. Since $F_{\pm 1}$ is squarely nonalternating and contains two of the four edges incident to $x$ and two of the four edges incident to $y$, the faces $F_{\pm 1}$ also have the property that their overedge and underedge share both endpoints. Since $D$ is prime, this implies that it is a two-crossing diagram of the split link of two components.
\end{proof}

\begin{lemma}\label{no 3}
Suppose that $D$ is a prime squarely nonalternating diagram, other than a two-crossing diagram of the two-component split link, satisfying (R1) and (R2).  Let $y$ be an endpoint of a nonalternating edge $e$. Then $y$ is either a patch center or exactly two faces containing $y$ in their boundary are nonalternating and two are alternating. The two nonalternating faces are adjacent along $e$ and the two alternating faces are adjacent. In particular, if $y$ is an endpoint of both an overedge and an underedge, then $y$ is a patch center.
\end{lemma}
\begin{proof}
Suppose that $y$ is an endpoint of a nonalternating edge $e_2$. Since $(P,G)$ is prime, there are exactly four distinct edges of $G$ having an endpoint at $y$ and there are four distinct faces containing $y$ in their boundary. Let $e_1, (e_2 = e), e_3, e_4$ be the edges with endpoints at $y$, listed in cyclic order. Let $F_i$ be the face containing $e_i \cup e_{i+1}$ (indices mod 4) in its boundary. Then $F_1$ and $F_2$ are nonalternating.

By (R1), $e_1$ is alternating if and only if $F_4$ is alternating and $e_3$ is alternating if and only if $F_3$ is alternating. If $e_1$ is alternating, then $F_4$ is alternating, and by (R2), $F_3$ is also alternating. If $e_3$ is alternating, then $F_3$ is alternating, and by (R2), $F_4$ is also alternating. Thus, $F_4$ is alternating if and only if $F_3$ is alternating. They are nonalternating if and only if $y$ is a patch center.
\end{proof}

\begin{lemma}\label{nonalt adj}
Suppose that $D$ is a prime squarely nonalternating diagram, other than a two-crossing diagram of the two-component split link, satisfying (R1) and (R2). If $F, F'$ are two nonalternating faces sharing a vertex $y$ in their boundaries, then either they are adjacent along a nonalternating edge or the vertex is a patch center for a patch containing $F, F'$.
\end{lemma}
\begin{proof}
Every vertex is contained in the boundaries of precisely four faces. If $F$ and $F'$ are adjacent, then (R1) implies they are adjacent along a nonalternating edge. If they are not adjacent, let $F''$ be one of the other faces containing $y$ in its boundary. It is adjacent to both $F$ and $F'$, so by (R2) it must be nonalternating. Consequently, the edges shared by $F$ with each of $F$ and $F'$ are nonalternating. In particular, $y$ is the endpoint of a nonalternating edge, so by Lemma \ref{no 3}, $y$ is a patch center.
\end{proof}

\begin{lemma}\label{no bar}
Suppose that $D$ is a prime squarely nonalternating diagram satisfying (R1), (R2), and (R3). Each bar vertex is incident to three alternating faces and one nonalternating face. No bar vertex is the endpoint of two different bars.   
\end{lemma}
\begin{proof}
 Suppose that $x$ is a bar vertex that is not a patch center. Let $e$ be a bar having $x$ as an endpoint and let $y$ (necessarily $\neq x$) be the critical vertex which is the other endpoint of the bar. Lemma \ref{no 3} implies that there is a unique nonalternating face $F_1$ and a unique alternating face $F_4$ with $e$ in their boundaries.

Let $e = e_1, e_2, e_3, e_4$ be the four (necessarily distinct) edges having an endpoint at $x$, in cyclic order. Let $F_2, F_3$ be the other (necessarily distinct) faces having $x$ in their boundary, so that $F_1, F_2, F_3, F_4$ are in cyclic order. Let $e_i = F_i \cap F_{i+1}$ (indices mod 4). Since $e$ is alternating, $e_4$ and $e_2$ are the overstrands at $e_1$. Since $F_4$ is alternating and neighbors the nonalternating $F_1$, the face $F_3$ must also be alternating by (R2). 

If $e_2$ were nonalternating, then $F_4$ would contain the critical vertex $y$ and $F_3$ would contain $x$, and so by (R3) we would have $x=y$, contradicting the fact that $y$ is the endpoint of four distinct edges. Consequently, $e_2$ is alternating. By (R1), $F_2$ must also be alternating, as desired.

Suppose $x$ is the endpoint of two different bars $b, b'$. Those bars are understrands at $x$, since they are alternating. The alternating faces containing those bars each contain a critical vertex in their boundary, by the definition of bar. Hence, by (R3) those critical vertices must be the same. Therefore, $b \cup b'$ is a simple closed curve in $P$ which is disjoint from the graph $G$ except at the vertices $x$ and $y$. Push it slightly into $\mc{R}$ to create a simple closed curve $\gamma$ intersecting $G$ transversally in exactly two points. Since $y$ is a critical vertex, the other endpoint $y'$ of the underedge $e'$ is not at a bar vertex. Thus, $y$ and $y'$ lie on opposite sides of $\gamma$, and we contradict the primality of the diagram.
\end{proof}

\section{Menasco circles}\label{sec: Menasco Circles}

In this section, let $D = (P,G)$ be any diagram.

\begin{figure}
    \includegraphics[scale=0.5]{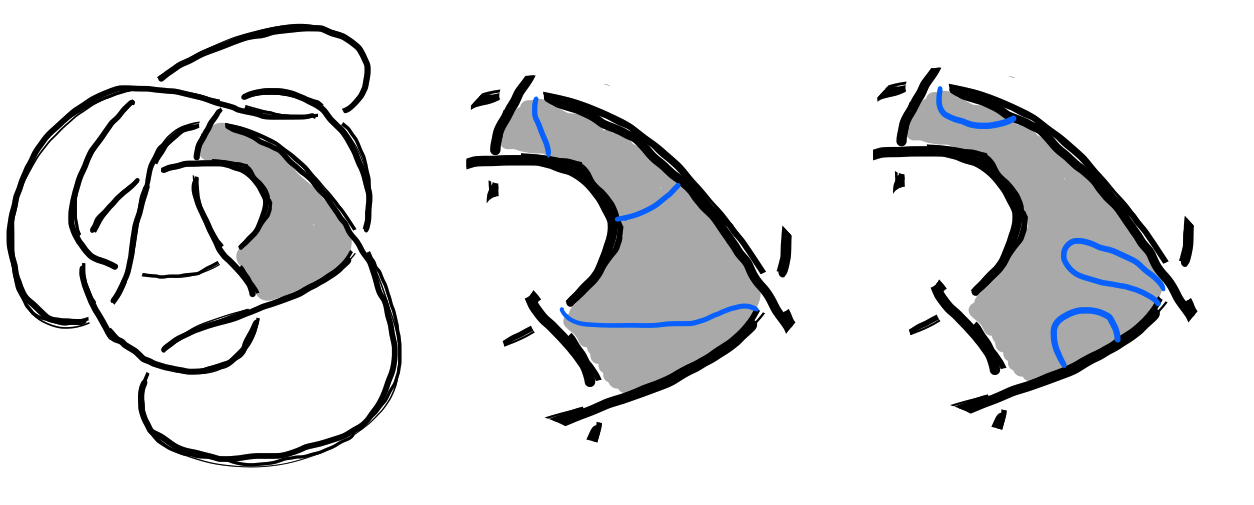}
    \caption{Left: A diagram with a face shaded. Middle: Three Menasco arcs in that face. Right: Three arcs that are not Menasco arcs.}
    \label{MenascoArc}
\end{figure}

\begin{definition}
A \defn{Menasco arc} \cites{Menasco1, Menasco2} is an arc $\sigma$ properly embedded in a disc face $F$, transverse to $\boundary F$, such that (see Figure \ref{MenascoArc}):
\begin{enumerate}
    \item For each crossing $x \in \boundary F$, $\sigma \cap \phi_x(\gamma) = \nil$.
    \item For each crossing, $x \in \boundary F$, $\sigma \cap \phi_x(D)$ is either empty or, in $\sigma$, is a regular neighborhood of a single endpoint of $\sigma$.
    \item $\sigma$ does not have both endpoints on the same shrunken edge and if $\sigma$ has an endpoint on a shrunken edge $\widehat{e}$, then its other endpoint does not lie in $D_x$ for any endpoint $x$ of $e$. 
\end{enumerate}
If $\sigma$ is a Menasco arc and $x$ is a crossing such that $\sigma \cap \phi_x(D) \neq \nil$, we say that the endpoint of $\sigma$ in $\phi_x(D)$ is \defn{at} $x$.
\end{definition}

\begin{figure}
    \includegraphics[scale=0.5]{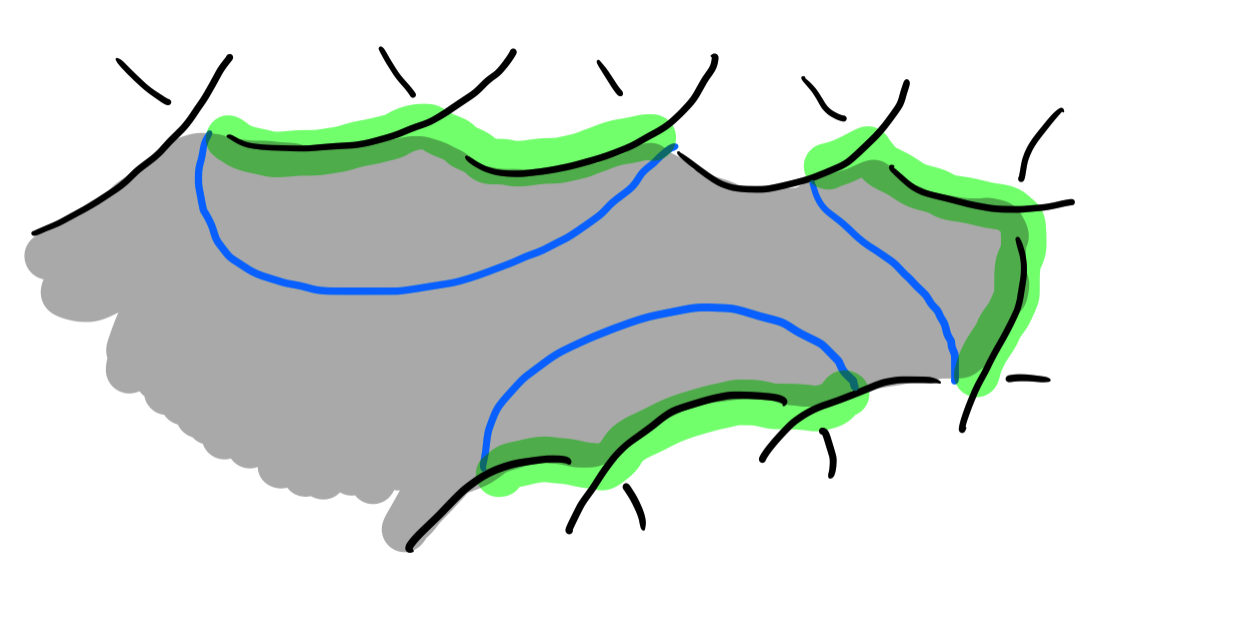}
    \caption{Examples of the arcs $\sigma$ and paths $\phi$ (highlighted) in the statement of Lemma \ref{opp side lemma}.}
    \label{MenascoAlt}
\end{figure}

A slight variation of the proof of Lemma \ref{num nonalt} shows the following, which is implicit in Menasco's work. See Figure \ref{MenascoAlt}.

\begin{lemma}[Menasco]\label{opp side lemma}
Suppose that $\sigma$ is a Menasco arc in a face $F$ with endpoints $x_1, x_2$. Suppose that there is an edge path $\phi$ in $\boundary F$ from $x_1$ to $x_2$ containing only alternating edges (and subarcs of alternating edges).
\begin{enumerate}
    \item If $x_1, x_2$ are at crossings, then the overstrands at $x_1$ and $x_2$ lie on opposite sides of $\sigma$. This is always the case if $F$ is alternating.
    \item If one of $x_1, x_2$ (say $x_1$) is at a crossing and the other is in a shrunken edge $\wihat{e}$, then an overstrand at $x_1$ is contained in $\phi$ if and only if an overstrand at the vertex (i.e. crossing) of $e$ in $\phi$ is not contained in $\phi$.
    \item If $x_1, x_2$ lie in shrunken edges $\wihat{e_1}, \wihat{e_2}$ of $G$ (necessarily $e_1 \neq e_2$), then $\phi \cap e_1$ contains an overstrand at crossing if and only if $\phi \cap e_2$ does not contain an overstrand at a crossing.
\end{enumerate}

\end{lemma}

\begin{proof}
The path $\phi$ contains edges of $G$ and zero, one or two partial edges of $G$, corresponding to whether or not zero, one, or two of the endpoints $x_1, x_2$ of $\sigma$ lie in shrunken edges of $G$. Consider these partial edges and endpoints (respectively) also as edges and vertices of the cycle $\phi \cup \sigma$.

Suppose $e$ is an edge of $\phi \cup \sigma$ having an endpoint at a vertex $x$, label the end of $e$ near $x$ as follows. If $x$ is a crossing and $e \neq \sigma$, use the same labelling as in the proof of Lemma \ref{num nonalt}. If $x$ is a crossing and $e = \sigma$, label the end of $e$ by $+1$, if $\phi$ contains an understrand at $x$ and $-1$ if $e$ contains an overstrand at $x$. If $x$ lies in a shrunken edge $\wihat{e}$, let $y$ be the endpoint of $e$ on the other side of $\sigma$ from the partial edge containing $x$. Give the end of the partial edge at $x$ the same label that $e$ has at $y$ and give the end of $\sigma$ at $x$ the label of opposite sign. The sum of the two labels at each vertex of $\phi \cup \sigma$ is 0. So, as we circumnavigate $\phi \cup e$, the labels sum to 0.

If $\phi$ contains only alternating edges of $G$ then each edge of $G$ contained in $\phi$ contributes 0 to the sum. Hence, the sum of the labels at the ends of $e$ is 0. Consequently, at one of $x_1$ and $x_2$, $\phi$ contains the overstrand and at the other it does not, proving (1).

To prove (2), notice that one may produce a Menasco arc $\sigma_2$ by extending $\sigma$ at $x_2$ to the vertex in $\phi\cap e$ via a partial edge before perturbing slightly so that $\sigma_2 \subset F$. Applying (1) to $\sigma_2$ yields (2).

As for (3), one can obtain a Menasco arc $\sigma_3$ by extending $\sigma$ at $x_1$ to the vertex in $\phi \cap e_1$ and at $x_2$ to the vertex in $\phi \cap e_2$ before perturbing slightly so that $\sigma_3 \subset F$. Applying (1) now finishes (3).
\end{proof}

\begin{figure}
    \includegraphics[scale=0.35]{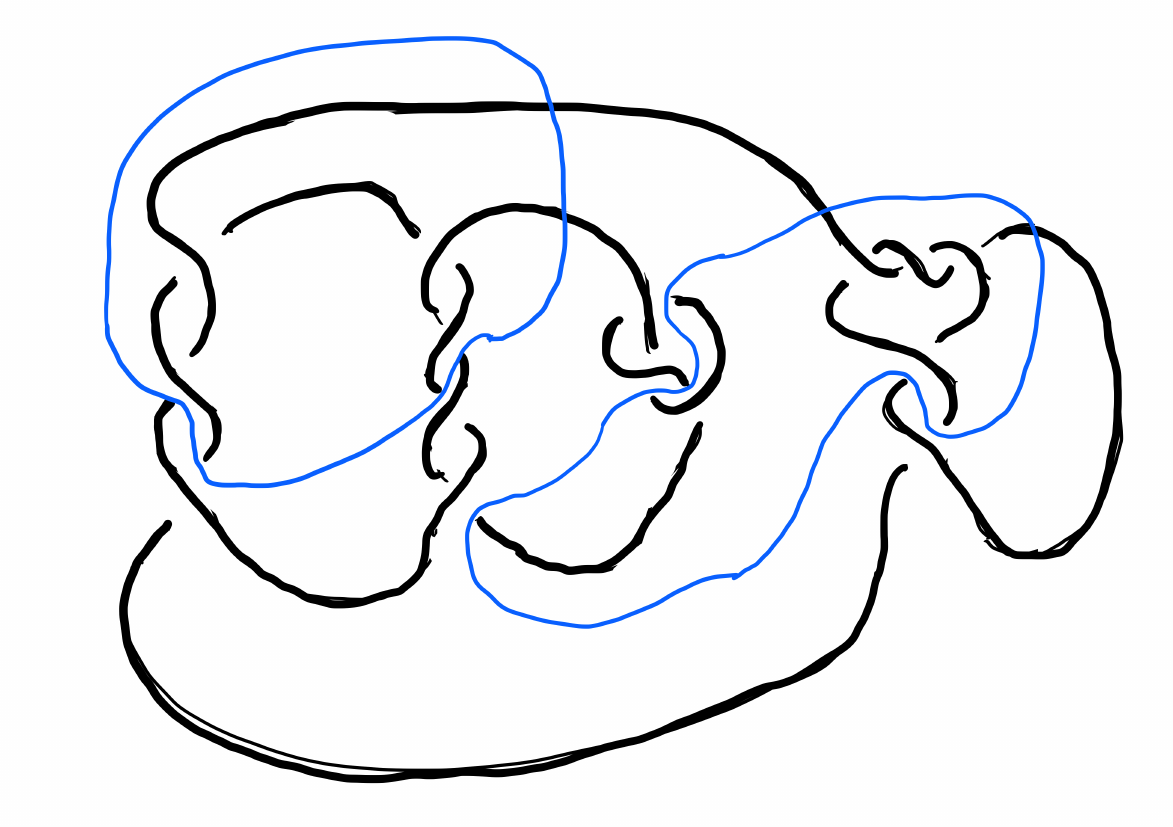}
    \caption{Two examples of a Menasco 2-circles.}
    \label{MenascoCircle}
\end{figure}

A \defn{Menasco circle} (Figure \ref{MenascoCircle}) is a simple closed curve $\sigma \subset P$ such that the following hold:
\begin{enumerate}
    \item The intersection of $\sigma$ with each face is the disjoint union of Menasco arcs.
    \item If for some vertex $x$, $\sigma \cap \phi_x(D_x) \neq \nil$, then $\sigma$ is also disjoint from each edge of $G$ having an endpoint at $x$.
    \item $\sigma$ does not intersect any edge of $G$ more than once.
    \end{enumerate}

A Menasco circle that intersects the shrunken edges no more than $k$ times is a Menasco $k$-circle.

A finite collection of pairwise disjoint simple closed curves (``circles'') in $P$ is in \defn{Menasco standard form}\footnote{Note that we are giving conditions on curves, not on surfaces. For instance, in \cite{Menasco2}, there is the additional requirement that each circle bounds a disc above/below the bubbled surface. Our philosophy is that of normal surface theory: first we specify what normality means for curves in surfaces with handle decompositions, then for surfaces in 3-manifolds with handle decompositions.} if each component is a Menasco $k$-circle for some $k$. 

\begin{remark}
    In \cite{Menasco1}, Menasco associates a cyclic word in the letters $P$ (for ``puncture'') and $S$ (for ``saddle'') to each Menasco Circle. We will not be considering these words, as such; however it may be useful to note that they arise when as we circumnavigate the circle we record a $P$ each time the circle intersects a shrunken edge and an $S$ each time it intersects an image of the platonic crossing disc. 
\end{remark}

\begin{figure}
    \includegraphics[scale=0.5]{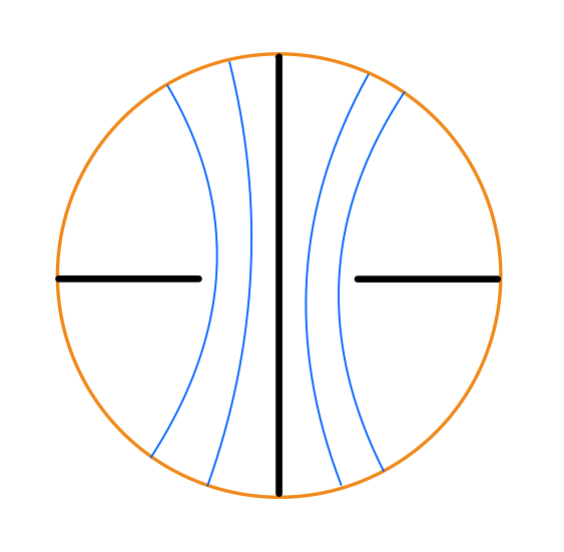}
    \caption{An example of the Pairing Fact: there are Menasco circles passing through each side of the overstrand in the image of the platonic crossing disc.}
    \label{fig:Pairing}
\end{figure}

We say that a collection of circles $\mc{S}$ in Menasco standard form satisfies the \defn{pairing fact} (see Figure \ref{fig:Pairing}) if the following statement holds:

\begin{pairing fact} ~\newline
If $x$ is a crossing such that $\mc{S} \cap \phi_x(D_x) \neq \nil$, then there are arcs of $\mc{S} \cap \phi_x(D_x)$ on each side of the overstrand in $\phi_x(D_x)$.
\end{pairing fact}

\section{Menasco Circles in Raccoon Diagrams}\label{raccoon diagrams2}

Let $D = (P,G)$ be a prime raccoon diagram. Let $\mc{R}$ be the union of the squarely nonalternating rings and patches. The purpose of this section is to prove:

\begin{proposition}\label{Menasco prop}
 Suppose that $\mc{S}$ is a collection of Menasco circles such that at all but at most one are 0-circles and the other, if it exists, is a 2-circle. If $\mc{S}$ satisfies the Pairing Fact and $P$ is a sphere, then $\mc{S} = \nil$.
\end{proposition}

 We repeatedly use, without comment, the fact that a Menasco circle does not intersect the same vertex of $G$ more than once. We begin with some lemmas and then conclude the section with the proof of Proposition \ref{Menasco prop}. Throughout, assume that $\mc{S}$ satisfies the hypotheses of Proposition \ref{Menasco prop}. We will delay assuming that $P$ is a sphere until the very end of the argument. 

 \begin{definition}
     An element of $\mc{S}$ (from the statement of Proposition \ref{Menasco prop}) that is not a 0-circle is the \defn{exceptional circle} in $\mc{S}$.
 \end{definition}

\begin{lemma}\label{contained in ring}
Suppose that $\sigma \in \mc{S}$ is a 0-circle contained in $\mc{R}$. Then $\sigma$ bounds a disc in $\mc{R}$ intersecting $G$ precisely in a single underedge.   
\end{lemma}
\begin{proof}
Suppose that $\sigma \in \mc{S}$ is a 0-circle contained in a component $R \subset \mc{R}$. Since $D$ is prime (and reduced), it must pass through at least two vertices. Let $\sigma_0 \subset \sigma \setminus G$ be a component with endpoints $x,y$. The only edges internal to $R$ are overedges and underedges. The ring or patch $R$ is either a disc, an annulus, or a M\"obius band. In the latter two cases, every vertex of $G \cap R$ lies on $\boundary R$. In the former case, all but one does. Hence, without loss of generality, we may assume that $x \in \boundary R$. By Lemmas \ref{no 3} and \ref{nonalt adj}, there are exactly two nonalternating faces $F, F'$ which contain $x$ and they are adjacent along a nonalternating edge $e$. The curve $\sigma$ separates $e$ from the overstrand at $x$, so $e$ is an underedge. We may assume that $\sigma_0 \subset F$. If $y$ were not the endpoint of a nonalternating edge, then we contradict the assumption that $\sigma \subset R$.  If $y$ is the endpoint of a nonalternating edge, that edge is either $e$ or it is the overedge in $\boundary F$. In the latter case, $y$ must be a patch center and so we also have that $\boundary e = \{x,y\}$. Applying this observation to $\sigma \cap F'$, we see that the lemma holds.
\end{proof}

\begin{definition}
    A component $\sigma \in \mc{S}$ is \defn{innermost} if it bounds a subsurface of $P$ with interior disjoint from $\mc{S}$.
\end{definition}

\begin{figure}
    \includegraphics[scale=0.5]{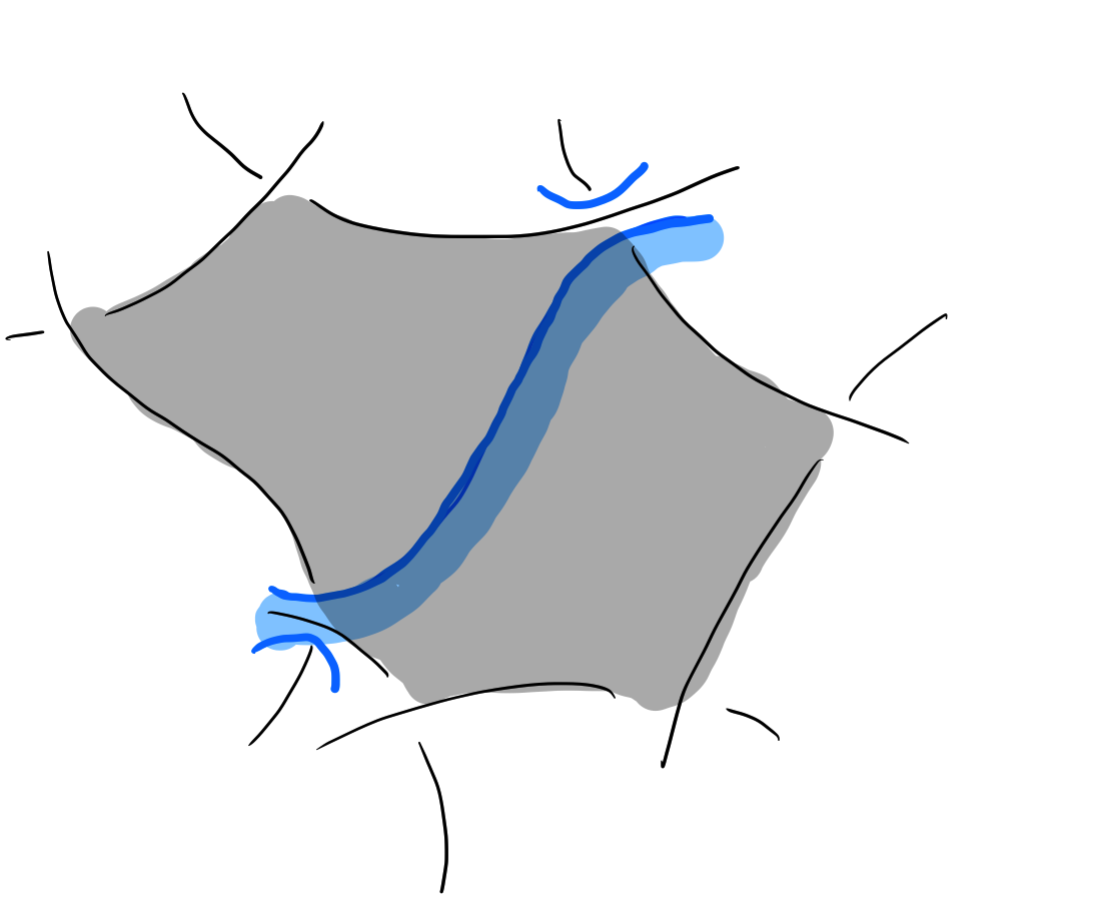}
    \caption{No arc of an innermost Menasco 0-circle can lie in an alternating face, assuming the Pairing Fact holds.} 
    \label{NoInnermostAlt}
\end{figure}

Menasco showed that if the diagram is alternating and lies on a sphere, then $\mc{S}$ is empty by showing that $\mc{S}$ cannot contain an innermost circle when, manifestly, if $\mc{S}$ is nonempty there must be one. Essentially the same argument shows the following. See Figure \ref{NoInnermostAlt}.

\begin{lemma}\label{jewel discs}
    Every innermost Menasco 0-circle in $\mc{S}$ is contained in $\mc{R}$ and bounds a disc in $\mc{R}$ intersecting $G$ solely in a single underedge.
\end{lemma}

\begin{proof}
    Suppose that $\sigma \in \mc{S}$ is an innermost 0-circle that bounds a subsurface $D \subset P$ with interior disjoint from $\mc{S}$. Suppose first that $\sigma$ intersects the interior of some alternating face $F$. Let $\sigma_0 \subset \sigma \cap F$ be an arc component having endpoints $x_0, x_1$ (necessarily distinct). By Lemma \ref{opp side lemma}, the overstrands at $x_0, x_1$ are on opposite sides of $\sigma$. Hence, the overstrand at one of the endpoints, say $x_0$, lies in $D$. The Pairing Fact then implies that there is a circle $\sigma' \in \mc{S}$ not equal to $\sigma$ such that $\sigma'$ passes through the crossing at $x_0$ on the opposite side of the overstrand from $\sigma_0$. This contradicts the assumption that $D$ was an innermost disc. Hence, $\sigma$ does not intersect the interior of any alternating face and therefore is contained in $\mc{R}$. The result follows from Lemma \ref{contained in ring}.
\end{proof}

\begin{figure}
    \includegraphics[scale=0.5]{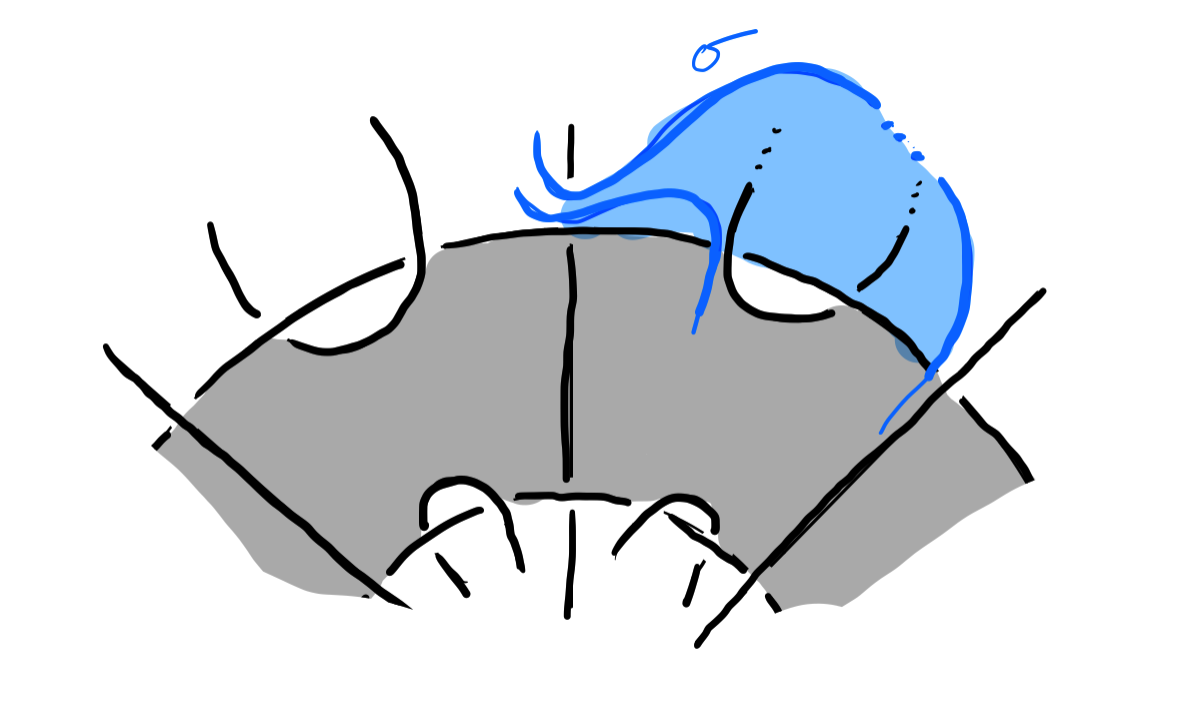}
    \caption{The arc $\sigma$ is the hypothetical arc cobounding a disc outside of a squarely nonalternating ring $R$ with a subarc of $\boundary R$ and intersecting $\mc{S}$ only in bar-parallel arcs.} 
    \label{bar parallel}
\end{figure}

If $\sigma \subset \mc{S} \setminus G$ is an arc contained in an alternating face, it is \defn{bar-parallel} if, in the complement of $G$, is parallel to one of the edges of a bar. See Figure \ref{bar parallel} for a depiction of the setup for the next lemma.

\begin{lemma}\label{Lem: bar parallel}
    Suppose that $\sigma \subset \mc{S} \setminus \mc{R}$ is a component disjoint from the shrunken edges. Assume it is either a loop passing through a critical vertex or an arc with both endpoints on the same component of $\boundary \mc{R}$. In either case, assume $\sigma$ bounds a subsurface $D \subset P$ with a subarc of $\boundary \mc{R}$ such that every component of $\mc{S} \cap (D\setminus \sigma)$ is bar-parallel. Then $\sigma$ is a bar-parallel arc
\end{lemma}

\begin{proof}
We will show that $\sigma$ is bar-parallel. Let $D$ be be the subsurface from the statement of Lemma \ref{Lem: bar parallel}. The arc $\sigma$ intersects the interiors of only alternating faces of $G$. Let $\sigma_0 \subset \sigma \setminus G$ be a component in such an alternating face $F_0$ and containing an endpoint $x_0$ of $\sigma$. Starting from $\sigma_0$, number the components of $\sigma \setminus G$ as $\sigma_0$, $\sigma_1$, $\hdots, \sigma_n$, in order. Consider the endpoints of $\sigma_i$ to be $x_i$ and $x_{i+1}$. Let $F_i$ be the face containing $\sigma_i$. Note that $F_i$ and $F_{i+1}$ are always adjacent.

Since $F_i$ is alternating, by Lemma \ref{opp side lemma}, the overstrands at $x_i$, $x_{i+1}$ lie on opposite sides of $\sigma_i$. In particular, for each $i$, either the overstrand at $x_i$ lies in $D$ or the overstrand at $x_{i+1}$ lies in $D$. Suppose it is $x_i$. Then the edge $e_i$ on the opposite side of the overstrand from $\sigma_i$ also lies in $D$. By the pairing fact, a component of $\mc{S}$ (different from the one containing $\sigma$) passes through $x_i$ on the same side of $\sigma$ as $e_i$. By the inductive hypothesis, either $e_i$ is an underedge in $\mc{R}$ or $e_i$ is a bar. Hence, in either case, $x_i$ is the endpoint of a bar, either a critical vertex or a bar vertex. Consequently, $n \in \{0,1\}$, since $\sigma$ is a component of $\mc{S}\setminus \mc{R}$. If $\sigma$ were a loop, we could push it away from the overstrands at its two vertices $x_0$ and $x_1$ to obtain a loop contradicting the primality of the diagram. Thus, $\sigma$ is an arc; its endpoints are distinct.

If $n = 0$, then $x_0$ and $x_1$ must be the endpoints of the bar edge contained in the face $F_0$ and $\sigma = \sigma_0$ is bar parallel, as desired. (This uses the hypothesis in the definition of ``raccoon diagram'' that every face is a disc.) Otherwise, $x_0$ and $x_2$ are endpoints of a bar edge and $x_1$ does not lie in $\boundary \mc{R}$, by (R2). For reasons of exposition, we split into cases.

\textbf{Case 1:} $x_0$ and $x_2$ are both critical vertices.

By (R3), $x_0 = x_2$. Thus, there is a loop component $\sigma'$ of $\mc{S}$ which passes through $x_0$ and $x_1$ and is otherwise disjoint from $G$. Isotope $\sigma'$ to be transverse to $G$ by pushing it away from the overstrands at $x_0$ and $x_2$ to get an embedded loop in $P$ intersecting $G$ transversally exactly twice. The crossings at $x_0$ and $x_1$ are on opposite sides of $\sigma'$ and so $(P, G)$ is composite.

\textbf{Case 2:} One of $x_0, x_2$ is a critical vertex and the other is a bar vertex.

Without loss of generality, assume that $x_0$ is a critical vertex and $x_2$ is a bar vertex. The face $F_0$ contains a bar and therefore a bar vertex $y_0$. Since $x_2$ is a bar vertex, the end of $\sigma$ lies between a shrunken bar  $\widehat{e}$ and $x_2$. Let $x'_2 \neq x_2$ be the other endpoint of the bar $e$. The faces $F_0$ and $F_1$ are adjacent alternating faces and $y_0$ and $x_2$ are bar vertices in their boundaries. By (R4), the critical vertices $x_0$ and $x'_2$ must be equal. Consider the loop $\gamma = \sigma_0 \cup \sigma_1 \cup e$. Isotope $\gamma$ slightly so as to be transverse to $G$; pushing it away from the overstrands at $x_0, x_1, x_2$. Then $\gamma$ is a loop intersecting $G$ transversally twice. One point of intersection lies near $x_0$ and the other near $x_1$.  The crossing vertices $x_0$ and $x_1$ are on opposite sides of $\gamma$ so $(P,G)$ is composite, a contradiction.

\textbf{Case 3:} Both $x_0, x_2$ are bar vertices. 

Let $e, e'$ be the bars containing $x_0, x_2$ respectively. By (R4), since $F_0$ and $F_1$ are adjacent, the bars $e, e'$ share a critical vertex $x$ as an endpoint and $F_0$ and $F_1$ are adjacent along an edge of $G$ with an endpoint at $x$. That edge is the unique edge of $G$ with an endpoint at $x$ that does not lie in $\mc{R}$. However, this implies that $F_0, F_1$ each contain $e, e'$ respectively in the boundaries. This contradicts the fact that the overstrands at $x_0, x_2$ lie outside of $D$. Thus, this case cannot occur.

Consequently, $\sigma = \sigma_0$ and so is bar-parallel. 
\end{proof}

\begin{figure}
    \includegraphics[scale=0.5]{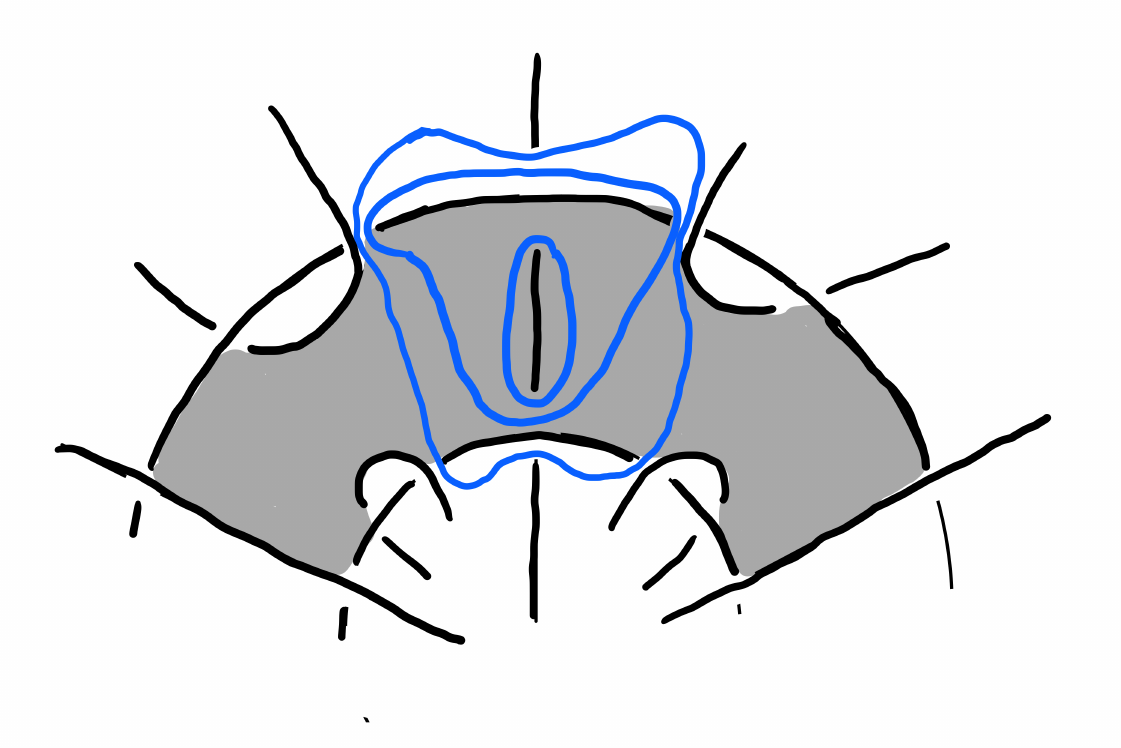}
    \caption{Type (1),(2), and (3) Menasco 0-circles.} 
    \label{fig: types}
\end{figure}

\begin{definition}
    A 0-curve $\sigma$ in $\mc{S}$ is a:
    \begin{itemize}
        \item \defn{Type (1)} curve if it is contained in $\mc{R}$ (and, therefore, bounds a disc intersecting $G$ exactly in a single underedge).
        \item \defn{Type (2)} curve if it bounds a disc in $P$ intersecting $G$ exactly in the union of an underedge and four bars incident to the endpoints of the underedge. The arcs $\sigma \setminus G$ consist of four bar-parallel arcs in alternating faces and two arcs in nonalternating faces joining bar vertices.
        \item \defn{Type (3)} curve if it bounds a disc in $P$ intersecting $G$ exactly in the union of an underedge and the two bars incident to one endpoint of the underedge. The arcs $\sigma \setminus G$ consist of two bar-parallel arcs and two arcs in nonalternating faces, each joining a bar vertex to a critical vertex.
    \end{itemize}
    See Figure \ref{fig: types}.
\end{definition}

\begin{corollary}\label{Cor: bar int}
    Suppose that $\sigma \subset \mc{S}$ is a 0-curve intersecting at most one component of $\mc{R}$ and bounding a disc $D \subset P$ such that each component of $\mc{S}$ interior to $D$ is a 0-curve intersecting a unique component of $\mc{R}$, then $\sigma$ is of Type (1), Type (2), or Type (3).
\end{corollary}

\begin{proof}
    Suppose that $\sigma \subset \mc{S}$ is a 0-curve intersecting at most one component $R$ of $\mc{R}$ and bounding a disc $D \subset P$ such that each component of $\mc{S}$ interior to $D$ also has those properties. Since innermost 0-curves are Type (1) by Lemmas \ref{contained in ring} and \ref{jewel discs}, without loss of generality we may assume that each curve of $\mc{S}$ internal to $D$ is of Type (1), Type (2), or Type (3). We will show that $\sigma$ is also.

    If $\sigma$ is completely internal to $R$, then it must be of Type (1) by Lemma \ref{jewel discs}. Suppose, therefore, that $\sigma$ intersects an alternating face in some arc $\sigma_0$. The overstrands at the endpoints of $\sigma_0$ lie on opposite sides of $\sigma$, so one of them is contained in $D$. The Pairing Fact implies that there is a component of $\mc{S}$ contained in the interior of $D$ and passing through the vertex at that endpoint. By the hypotheses, that component is of Type (1), (2), or (3), so the vertex is either a critical vertex or a bar vertex. 
    
    Without loss of generality assume that $x_0 \in \boundary R \cap \sigma$ is a critical vertex or bar vertex.  Number the vertices on $\sigma$ as $x_0, x_1, \hdots$ in order. Since $D$ is prime, $x_2 \neq x_0$. Observe that there is an arc of $\sigma \setminus \mc{R}$ having endpoints at distinct vertices.  By Lemma \ref{Lem: bar parallel}, each such arc is bar-parallel. Hence, $\sigma$ must contain a bar vertex and therefore intersects the interior of $R$. Additionally, $\sigma \setminus \boundary \mc{R}$ alternates between bar-parallel arcs external to $R$ and arcs interior to $R$. In particular $\sigma$ passes through only bar vertices and critical vertices. 
    
    We may assume that $x_0, x_2$ are bar-vertices and that $x_1$ is a critical vertex.  Let $e$ be the underedge with endpoint $x_1$. Observe that it must lie in $D$, as otherwise there would be two bar edges sharing a bar vertex. Let $\sigma_i \subset \sigma\setminus G$ be the arc with endpoints $x_i, x_{i+1}$ (indexing taken cyclically). Then $\sigma_0$ and $\sigma_1$ are both bar-parallel and $\sigma_2$ lies in $\mc{R}$. See Figure \ref{fig: types2} for depictions of each of the next cases.

    \begin{figure}
    \includegraphics[scale=0.5]{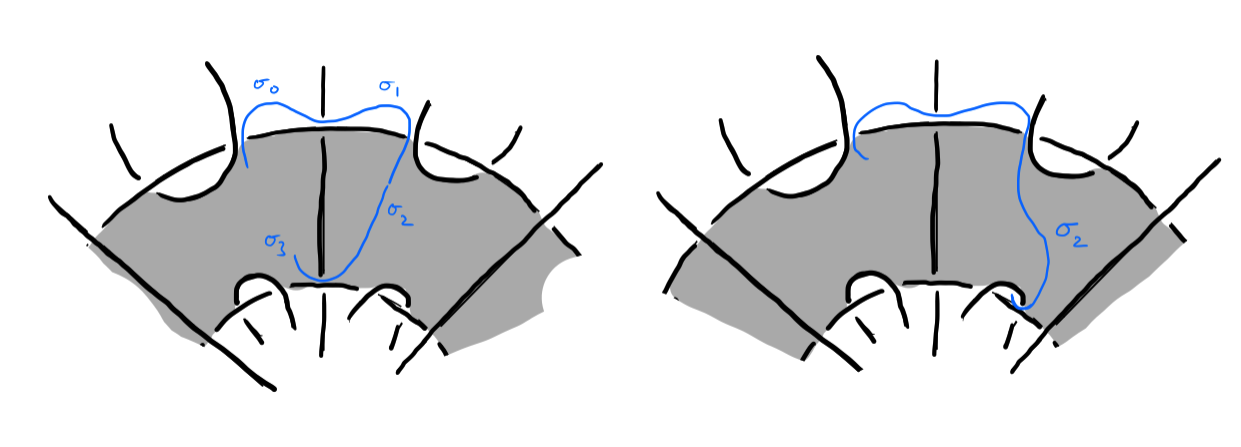}
    \caption{The cases in the proof of Corollary \ref{Cor: bar int}. Case 1 is on the left and Case 2 is on the right.} 
    \label{fig: types2}
\end{figure}

    \textbf{Case 1:} $\sigma_3$ also lies in $R$.

    In this case $\sigma_0 \cup \sigma_1\cup\sigma_2\cup \sigma_3$ passes through both endpoints of an underedge $e$. Since $\sigma$ passes only through critical vertices and bar vertices, and does not pass through any vertex more than once, it must be the case that $x_4 = x_0$ and $\sigma$ is of Type (3).
    
    \textbf{Case 2:} $\sigma_3$ does not lie in $R$.

    Since each face in $\mc{R}$ contains exactly two critical vertices and two bars, each adjacent to one of the critical vertices, the endpoints of $\sigma_2$  must be the two bar vertices in the face containing it. By (R2), $\sigma_3$ is bar-parallel and so must pass through the critical vertex (not equal to $x_0$) that is an endpoint of $e$. Since $\sigma$ does not pass through the same vertex twice, $x_0 = x_6$ and $\sigma$ is Type (2).
\end{proof}

\begin{lemma}\label{one intersection}
    Suppose that $\sigma \subset \mc{S}$ is a 0-curve bounding a disc $D$ disjoint from the exceptional circle of $\mc{S}$. Then $\sigma$ is of Type (1), (2), or (3).
\end{lemma}

\begin{proof}
    Suppose that $\sigma \subset \mc{S}$ is a 0-curve bounding a disc $D$ whose interior is disjoint from the exceptional curve of $\mc{S}$. If the lemma is false, then out of all such curves we may choose $\sigma$ and $D$ to be an innermost counterexample. This means that each component of $\mc{S}$ interior to $D$ is of Type (1), (2), or (3), but $\sigma$ is not. By Corollary \ref{Cor: bar int}, $\sigma$ must intersect more than one component of $\mc{R}$.

    Let $\sigma_0 \subset \sigma \setminus \mc{R}$ be an arc joining distinct components of $\mc{R}$.  By (R3), the arc $\sigma_0$ must pass through an alternating face $F$ not adjacent to any component of $\mc{R}$. Let $\sigma'_0 \subset \sigma_0 \cap F$ be a component. At one of its endpoints $x_0$, the overstrand is contained in $D$. The pairing fact then contradicts the fact that $D$ was innermost, since no component of $\mc{S}\setminus \mc{R}$ passing through $x_0$ can be bar-parallel.
\end{proof}

We can now finish proving Proposition \ref{Menasco prop}. Assume for the remainder that $P$ is a sphere. This assumption ensures that each component of $\mc{S}$ bounds a disc in $P$.

Suppose, first, that $\mc{S}$ does not contain an exceptional component. Consider the dual tree in $P$ to the components of $\mc{S}$. The edges incident to leaves are innermost curves and, therefore, intersect a unique component of $\mc{R}$. By Lemma \ref{Cor: bar int} and an induction argument, every component of $\mc{S}$ intersects a unique component of $\mc{R}$. By Lemma \ref{one intersection}, each component of $\mc{S}$ is of Type (1), (2), or (3). 

Let $e$ be an edge contained in a disc bounded by a component of $\mc{S}$ of type (1) and let $x, y$ be its endpoints. By the Pairing Fact, there must also be a component $\sigma \subset \mc{S}$ of type (2) or (3) passing through $x$ and also such a component passing through $y$. Let $e'$ be a bar with an endpoint at $x$ and let $x'$ be its other endpoint. The Pairing Fact applied to $x'$ and $\sigma$ implies that some component $\sigma'$ of $\mc{S}$ passes through $x'$ on the opposite side of the overstrand at $x'$ from $\sigma$. The component $\sigma'$ must, therefore, be of Type (2) or Type (3).  Hence, $x'$ is the endpoint of two different bar edges, contradicting Lemma \ref{no bar}.

Thus, $\mc{S}$ must contain an exceptional component $\tau$. 

Since $D$ is prime, $\tau$ must pass through a vertex of $G$. In fact, $\tau$ must pass through at least two (distinct) vertices $x,y$ of $G$, since $G$ is the image of a continuous function from a disjoint union of circles into the sphere $P$. By the Pairing Fact, there is a component of $\mc{S}$ on the opposite side of the overstrand at $x$ from $\tau$. That component is different from $\tau$, and so $\mc{S}$ contains one or more 0-curves. Each 0-curve $\sigma \subset \mc{S}$ bounds a disc in $P$ disjoint from $\tau$. As in the previous argument, we conclude that each 0-curve is of Type (1), (2), or (3). In fact, by the Pairing Fact, whenever $\tau$ passes through a vertex of $G$, there is a 0-curve passing through the vertex as well, on the opposite side of the overstrand from $\tau$. Since 0-curves are of Type (1), (2), or (3), the vertex must be a bar vertex or a critical vertex. 

If $\tau_0 \subset \tau \setminus G$ is a component with endpoints at vertices and contained in an alternating face, it is bar-parallel, since at one endpoint we have a critical vertex $x$ and at the other a bar vertex $y$. The 0-curve passing through $y$ but on the opposite side of the overstrand must be of Type (2) or Type (3), which implies that we have two bar edges sharing an endpoint at $y$, contradicting Lemma \ref{no bar}. Hence, any arc of $\tau \setminus G$ contained in an alternating face has one end in a shrunken edge. 

If $\tau$ passes through a critical vertex $x$ and, in $\phi_x(D_x)$, lies in $\mc{R}$, the Pairing Fact implies that there is a Type (2) or (3) curve $\sigma \subset \mc{S}$ passing through $x$ as well, on the opposite side of the overstrand from $\tau$.  Since $\tau$ and $\sigma$ are disjoint, we contradict the fact that $\tau$ is a Menasco 2-circle. Hence, $\tau$ does not pass through a critical vertex inside of $\mc{R}$.

Suppose $\tau$ passes through a critical vertex $x$, outside of $\mc{R}$. Incident to $x$ are two arcs $\tau_0$, $\tau_1$ of $\tau \setminus G$ contained in alternating faces. Let their other endpoints be $p, p'$, respectively. Since no component of $\mc{S}$ intersects both a vertex and an adjacent edge, $p, p'$ do not lie on $\boundary \mc{R}$. They also do not lie on the same edge as each other. Since $D$ is prime, there are two more components of $\tau\setminus G$ contained in alternating faces. The other endpoints of these edges cannot lie in shrunken edges and so must lie in critical vertices. This contradicts (R3). Thus, $\tau$ does not pass through a critical vertex outside of $\mc{R}$. Consequently, $\tau$ only passes through bar vertices.

\begin{figure}
    \includegraphics[scale=0.5]{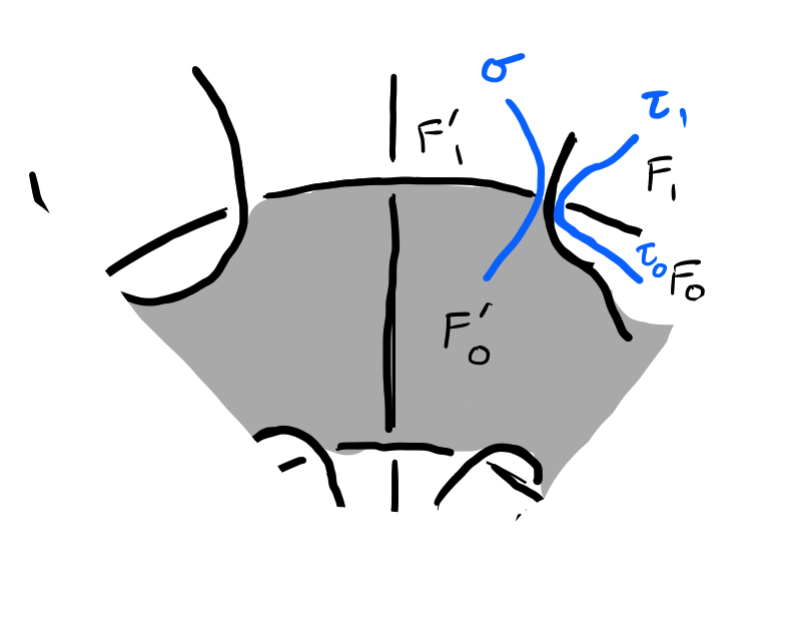}
    \caption{} 
    \label{fig: finaltau}
\end{figure}

Suppose that $\tau$ passes through a bar vertex $x$. By the Pairing Fact, also passing through $x$, but on the other side of the overstrand, is a component $\sigma \subset \mc{S}$, which must be a Type (2) or (3) component. Thus, $\tau$ passes through the bar vertex on the outside of $\mc{R}$. Since the four faces incident to $x$ are all distinct, there are two distinct faces $F_0, F_1$ containing (respectively) the components $\tau_0, \tau_1$ of $\tau\setminus G$ having $x$ as an endpoint. The two other faces $F'_0, F'_1$ incident to $x$ contain components of $\sigma\setminus G$ having $x$ as an endpoint. We may choose the notation so that cyclically around $x$, the faces are $F'_0, F_0, F_1, F'_1$, and $F'_0$ is a nonalternating face. Since $\boundary F'_0, \boundary F'_1$ contain the endpoint of a nonalternating edge (in fact, an underedge), by (R3) and the fact that $D$ is prime, neither $\boundary F_0$ nor $\boundary F_1$ contain an endpoint of a nonalternating edge. Consequently, both $F_0, F_1$ are alternating. Hence, the other endpoints of $\tau_0, \tau_1$ (apart from $x$), must be in shrunken edges. See Figure \ref{fig: finaltau}.

The curve $\tau$ must pass through at least two (distinct) vertices $x,y$ of $G$. Both are bar vertices. The previous argument applies to both $x$ and $y$, so we see that $\tau$ is contained in the union of four alternating faces. In particular, $\tau$ is disjoint from the interior of $\mc{R}$. The circle $\tau$ intersects each face in an arc having one endpoint at a vertex of $G$ and the other in a shrunken edge. The endpoints at vertices are at $x,y$.  Let $F_0$ and $F_1$ be faces which are  adjacent across an edge of $G$ containing a point of intersection between $\tau$ and a shrunken edge. Since $F_0$ and $F_1$ are adjacent alternating faces containing the bar vertices $x,y$ in their boundaries, we may apply (R4). We conclude that the bars with endpoints at $x,y$ have the same critical vertex and $F_0$ and $F_1$ are adjacent across an edge with an endpoint at that critical vertex. But this implies that $F_0$ and $F_1$ contain bars in their boundaries. Since $\tau$ passes through the bar vertex $x$, this implies that $\tau$ enters the interior of $\mc{R}$, a contradiction.
\qed

\section{Closed Surfaces in Menasco Standard Form}\label{sec: closed surf}
In this section we relate surfaces in a link exterior to Menasco circles.

As described in the introduction, if $D = (P, G)$ is a diagram with $P \subset S^3$ oriented, we can create a link $L \subset S^3$.  Here is a bit more detail. At each vertex $x$ of $G$, let $B_x \subset S^3$ be a 3-ball such that $B_x \cap P = D_x$ and so that all of the $B_x$ are pairwise disjoint. Then $P$ divides $\boundary B_x$ into two closed hemispheres $S^+_x$ and $S^-_x$ which are above and below $P$ (respectively). Let $S_\pm$ be the union of $P\setminus \bigcup_x D_x$ with all of the hemispheres $S^\pm_x$. There is a natural projection of $B_x$ onto $D_x$. Choose arcs $\alpha^\pm_x \subset S^\pm_x$ so that $\alpha^+_x$ projects onto the overstrand in $D_x$ and $\alpha^-_x$ projects to the arc of $G \cap D_x$ that contains the union of the two understrands. Let $L$ be the link in $S^3$ obtained by taking the union of all the $\alpha^\pm_x$ with $G \setminus \bigcup_x D_x$. We say that $L$ has diagram $D$. Conversely, given a link $L' \subset S^3$ and a general position projection of $L$ onto $P$, the link $L'$ is isotopic in $S^3$ to the link $L$ created by the previous construction applied to the projection of $L$ equipped with over/under information at each double point. Note that we have induced diagrams on each of $S_\pm$, where the diagram on $S_+$ projects to the diagram on $P$ and the diagram on $S_-$ projects to the diagram obtained by reversing all the crossings (i.e. rotating each $\phi_x$ by $\pi/2$).

Given a closed or meridional surface $S \subset S^3 \setminus L$, we say that it is in \defn{Menasco standard form}, if its intersection with each of the balls $B_\pm$ bounded by $S_\pm$ and with interiors disjoint from $P$ is a collection of discs, the intersection with each $B_x$ is a collection of discs, and $S \cap S_\pm$ consists of Menasco circles in each of the induced diagrams. Menasco proved that if $S$ is orientable and c-essential, then there is an ``equivalent'' surface in Menasco standard form. If $L$ is split, then $S'$ is an essential sphere. If $L$ is nonsplit and $L$ is composite, then $S'$ is an essential meridional annulus. If $L$ is nonsplit and prime then $S'$ is isotopic to $S$ in the exterior of $L$.

\begin{proposition}\label{thm: closed and prime}
    Suppose that a link $L \subset S^3$ has a raccoon diagram $(P, G)$ on a Heegaard sphere $P$. Then the exterior of $L$ does not admit a c-essential closed, orientable surface or meridional annulus. In particular, $L$ is non-split, noncomposite, and nonsatellite.
    \end{proposition}

If $D$ contains no patches, then, by Theorem \ref{thm: adequate} below, it is adequate. In this case, the fact that $L$ is nonsplit also follows \cite[Corollary 3.2]{Thistlethwaite}. Additionally, unlike in Menasco's original paper \cite{Menasco1}, our proof that $L$ is not composite does not require switching from $S_-$ to $S_+$.

\begin{proof}
    Suppose that $D$ is a raccoon diagram for a link $L$. If $S \subset S^3 \setminus L$ is a c-essential, orientable, closed or meridional surface, there is such a surface $S'$ in Menasco standard form, as above. 
    
     Let $\mc{S} = S' \cap S_+$ be the corresponding Menasco circles. If $S'$ is closed, then they are all 0-circles. If $S'$ is a meridional annulus, then, as in \cite{Menasco1}, across the components of $\mc{S}$ there are exactly two total intersections with interiors of edges of $G$. In fact, since $G$ is the diagram of a link $L$ (and not, for instance, a spatial graph) each component of $\mc{S}$ intersects interiors of edges of $G$ an even number of times. So, one component $\tau$ of $\mc{S}$ is a 2-circle and all other components are 0-circles. Note that in any case, $\mc{S}$ satisfies the Pairing Fact and that the hypotheses of Proposition \ref{Menasco prop} are satisfied. But this implies that $\mc{S}$ is empty, a contradiction. Thus, $L$ is neither split nor composite, and there are no closed c-essential  surfaces in its complement. 
\end{proof}    

\section{Surfaces with boundary in Menasco Standard Form}\label{sec: surf bd}
In this section, we prove the remainder of Theorem \ref{main thm}. We start by reviewing \cite{Menasco2}. We give an abbreviated account. 

Suppose that $D = (P,G)$ is a diagram with $P = S^2 \subset S^3$. Let $L$ be the corresponding link. By projecting through the crossing balls, we identify the diagram on $P$ with the $(S_+, L \cap S_+)$. Suppose that $S \subset S^3 \setminus L$ is a closed or meridional orientable surface in Menasco standard form. Suppose also that $\Delta$ is a compressing disc or meridional compressing disc for $S$. In \cite{Menasco2}, Menasco extended the definition of standard form so as to apply to $\Delta$. Start by isotoping $\Delta$ so that it has transverse intersection with $P$. Its intersection with $P$ is then the union of simple closed curves and arcs with endpoints on $S \cap P$. We may assume these endpoints are disjoint from any meridional boundary components of $S$. A \defn{loop of arcs} is a sequence of arcs in $S \cap P$ and $\Delta \cap P$ whose union is a simple closed curve in $P$. 

\begin{definition}[Menasco]
    $\Delta$ is in \defn{standard position} if:
    \begin{enumerate}
        \item No arc of $(\Delta \cap P)\setminus S$ is an inessential loop or arc.
        \item No loop of $\Delta \cap P$ or loop of arcs intersects a crossing more than once.
        \item Each loop of $\Delta \cap P$ or loop of arcs bounds a disc in $B_+$
        \item No loop of arcs intersects a crossing and an adjacent edge of $S \cap P$.
    \end{enumerate}
\end{definition}

We import the terminology of Menasco $k$-circles to apply also to the arcs of $\Delta \cap P$. Note that if $\Delta$ is in standard form, the pairing condition is satisfied for the collection of arcs and circles $\Delta \cap P$.

Suppose that $D$ is a raccoon diagram with $P = S^2 \subset S^3$. Let $R \subset \mc{R}$ be a ring. In the interior of $R$, we can find a simple closed curve $\sigma_R$ intersecting each overedge and underedge in $R$ exactly once. Then $\sigma_R$ bounds discs $D^\pm_R$ above and below $P$, and $S_R = (D^-_R \cup D^+_R)\setminus L$ is a meridional planar surface. Let $S$ be the union of all such $S_R$. Observe that it is in Menasco standard form.

\begin{proposition}\label{Ess tangle}
$S$ is essential in $S^3 \setminus L$.
\end{proposition}
\begin{proof}
    Since, by definition, $D$ is prime, each component of $S$ has at least four boundary components. It suffices to show, therefore, that it is incompressible.  

    Suppose to the contrary that it is. Let $\Delta$ be a compressing disc for $S$ with boundary contained in a component $S_R \subset S$. By \cite[Lemma 4]{Menasco2}, we may assume that $\Delta$ is in standard position. Note that $\Delta$ is disjoint from all other $S_{R'}$. Let $P_0$ be the component of $P \setminus \sigma_R$ containing $D \cap P$.

    Recall that $\mc{S} = D \cap P$ is a collection of Menasco arcs and circles satisfying the pairing condition. Each is a 0-circle or 0-arc. The arcs and circles are all disjoint from the cores of the rings of $\mc{R}\setminus R$. If there is a circle, there must be an innermost such. As in the proof of Lemma \ref{jewel discs}, that circle would be a Type (1) curve interior to a patch.  
    
    Consider an outermost arc $\zeta$ bounding an outermost disc $E \subset P_0$ whose interior is disjoint from $\mc{S}$. As before, if some component of $\zeta \setminus G$ lies in an alternating face and has endpoints at crossings, the Pairing Fact will contradict the assumption that $\zeta$ is outermost. We conclude that $\zeta \subset R$. It is then straightforward to continue on and adapt the proof of Proposition \ref{Menasco prop} to show that $\mc{S}$ is empty.
\end{proof}

\begin{corollary}
    A knot or link admitting a raccoon diagram on a Heegaard sphere having at least one ring is nontrivial and not a torus knot or link.
\end{corollary}
\begin{proof}
    The unknot and torus knots and links do not admit essential meridional surfaces.
\end{proof}

\section{Adequate diagrams}\label{sec: adequate}
In this section we review the definition of adequate diagrams and prove that raccoon diagrams without patches are adequate.

\begin{figure}[ht!]
\labellist
\small\hair 2pt
\pinlabel {A} [r] at 194 305
\pinlabel {B} [l] at 375 305
\pinlabel {$\alpha_A$} [l] at 152 133
\pinlabel {$\alpha_B$} [l] at 434 133
\endlabellist
\includegraphics[scale=0.35]{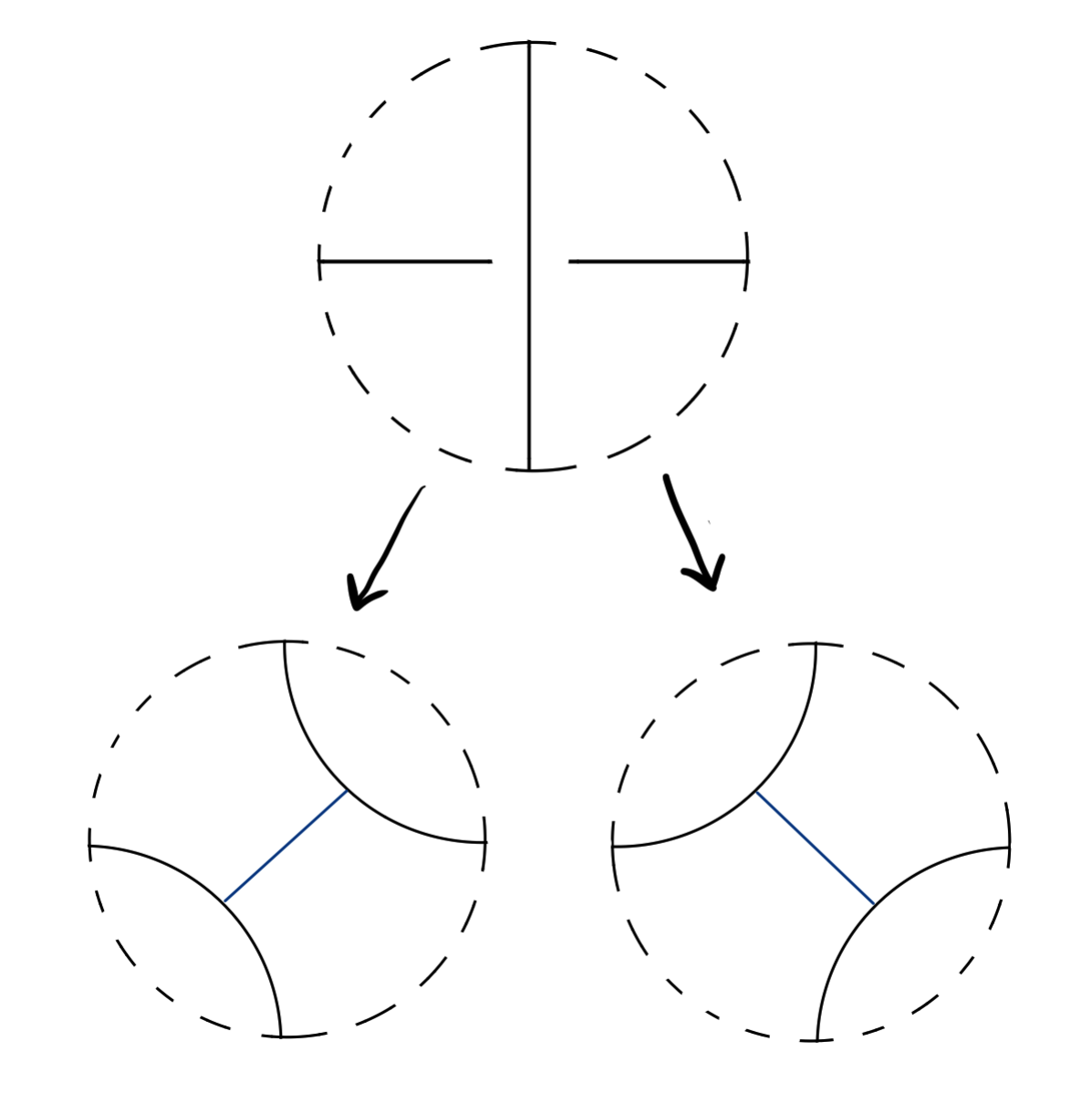}
\caption{The $A$-smoothing is on the left and the B-smoothing is on the right. The arcs $\alpha_A$ and $\alpha_B$ are the crossing arcs.}
\label{smoothing}
\end{figure}

Consider the platonic crossing disc $(D, \gamma)$. As in Figure \ref{smoothing}, there are two possible ways to smooth the crossing. We could replace $\gamma$ with:
\[
\gamma_A = \{(x,y) : (x-1)^2 + (y-1)^2 = 1 \text{ or } (x+1)^2 + (y+1)^2 = 1 \} \cap D
\]
or with
\[
\gamma_B = \{(x,y) : (x+1)^2 + (y-1)^2 = 1 \text{ or } (x-1)^2 + (y+1)^2 = 1 \} \cap D.
\]

It is also useful to consider the arcs that record the smoothing:
\[
\begin{array}{rcl}
\alpha_A &=& \{(x,x) : |x| \leq (2-\sqrt{2})/2\} \\
\alpha_B &=& \{(x,-x) : |x| \leq (2-\sqrt{2})/2\} \\
\end{array}
\]

Suppose $(P,G)$ is a diagram and that $x$ is a vertex. If in the image $\phi_x(D)$, we replace $G \cap \phi_x(D)$ with the A-smoothing (B-smoothing) $\phi_x(\gamma_A)$ ($\phi_x(\gamma_B)$) instead of $\phi_x(\gamma)$, we say that we have applied the A-smoothing (B-smoothing) to the crossing $x$. (The A-smoothing is also called a $+$-smoothing and the B-smoothing a $-$-smoothing.) The image of $\alpha_A$ or $\alpha_B$ is called the \defn{crossing arc} at the smoothing. The result of applying an A-smoothing or a B-smoothing to each crossing of a diagram is a collection of simple closed curves (called \defn{state circles}) in $P$. Each crossing arc either joins a simple closed curve to itself or joins two distinct simple closed curves. The \defn{all A-smoothing} (\defn{all B-smoothing}) of $(P,G)$ is the result of applying the A-smoothing (B-smoothing) to every vertex of $G$.

\begin{definition}[{Lickorish-Thistlethwaite \cite{LT}}]
    The diagram $(P,G)$ is \defn{A-adequate} (\defn{B-adequate}) if no crossing arc in the all-A smoothing (all B-smoothing) joins a state circle to itself. It is \defn{adequate} if it is both A-adequate and B-adequate. It is \defn{semi-adequate} if it is A-adequate or B-adequate.
\end{definition}

The following theorem generalizes \cite[Propositions 4 and 5]{LT} to tangle sums of tangles with more than four ends.

\begin{theorem}\label{thm: adequate}
    Suppose that $(P, G)$ is a reduced prime squarely nonalternating diagram satisfying (R1) without patches. Then, $(P, G)$ is an adequate diagram. 
\end{theorem}

\begin{proof}
Let $e$ be a nonalternating edge of $(P,G)$ with endpoints $x,y$ and contained in the boundaries of (distinct) faces $F, F'$. Let $S$ be the state circle in the all-A smoothing of $(P,G)$ which contains $\widehat{e}$. Then $S$ contains one of the two shrunken bars at each of $x,y$. Since $e$ is nonalternating, those bars lie on opposite sides of $e$.  

Fix a specific underedge $e_1$ contained in a squarely nonalternating ring $R$ and let $S$ be the state circle containing $\widehat{e}_1$ in an all-A smoothing of $(P,G)$. Traverse $S$, beginning with $\widehat{e_1}$ and number the shrunken edges encountered by $\widehat{e_1}, \widehat{e_2}, \hdots$. As noted above, $\widehat{e_2}$ is a bar. Let $F_1$ be the face containing it. In $\boundary F$ the edge $e_2$ is contained in an alternating path $\zeta$ joining nonalternating vertices. An induction argument shows that each shrunken edge in $\zeta$ lies in $S$. As we follow $S$, after traversing the shrunken edges of $\zeta$ we come to the endpoint of a shrunken overedge $\widehat{e_k}$; the edge $e_k$ is the overedge of $F_1$. The shrunken edge $\widehat{e_{k+1}}$ is the shrunken bar at the other endpoint of $e_k$. By the previous paragraph, it is not contained in $\boundary F_1$. Continuing on, by (R1), we see that $S$ contains all the shrunken nonalternating edges in $R$, and exactly one alternating path joining nonalternating vertices in the boundary of each face of $R$. Observe, therefore, that no crossing arc joins $S$ to itself.
 
Suppose $F$ is an alternating face and that, when traversing $\boundary F$, we encounter the edges $e_1, \hdots, e_n$. An induction argument shows that there is a state circle $S$ containing exactly the shrunken edges $\widehat{e_1}, \hdots, \widehat{e_n}$. Since the diagram is reduced, no face is incident to itself at a vertex, so no crossing arc joins $S$ to itself. Hence, $(P,D)$ is A-adequate. The symmetric argument shows that it is also B-adequate, and therefore adequate.
\end{proof}

\begin{corollary}
    If a link $L$ admits a nontrivial, reduced raccoon diagram $D$ without patches, then $L$ is a prime link and its crossing number is equal to $n$.
\end{corollary}

\begin{proof}
   This is immediate from \cite[Corollary 3.4]{Thistlethwaite} which shows that all nontrivial reduced alternating diagrams minimize crossing number for the links they represent.
\end{proof}

\begin{remark}\label{patch adequacy}
    A raccoon diagram $D$ with patches is neither A-adequate nor B-adequate. To see this, consider the diagram $D_{alt}$ obtained by changing the crossings at each patch center. The all-A and all-B state graphs for $D_{alt}$ have blocks that are homogeneous, in the sense of \cite{Ozawa}. The block vertices correspond to the cores of the rings in $D$, as in the proof of Theorem \ref{thm: adequate}. 
    
    For simplicity, consider the case when $D_{alt}$ is alternating (i.e. when there are no rings). In this case, the state circles of the all-A smoothing of $D_{alt}$ are (smoothed) boundaries of faces of $D_{alt}$. Since the diagram is reduced, near each crossing there are exactly two state circles, each containing a smoothed arc from the crossing.  By (R1) and (R2), no state circle contains a smoothing arc from more than one patch center. Since $D$ is obtained from $D_{alt}$ by changing the crossings at the patch centers, the state circles of the all-A smoothing of $D$ are obtained by merging the state circles at each patch center from the all-A smoothing of $D_{alt}$. In particular, $D$ is not A-adequate. A symmetric argument shows that $D$ is not B-adequate. By (R1) and (R2), this argument is unaffected by the presence of rings, so any raccoon diagram with patches is neither A-adequate nor B-adequate. 
\end{remark}

As discussed in the introduction, we conjecture that a link in $S^3$ with a raccoon diagram on a Heegaard sphere is hyperbolic, and in particular nontrivial.

\end{document}